\documentclass[12pt,reqno]{amsart}
\usepackage[T1]{fontenc}
\usepackage{lmodern}
\usepackage{amsmath,amssymb,amsthm,mathtools}
\usepackage{aliascnt}
\usepackage{etoolbox}
\makeatletter
\patchcmd{\@maketitle}{\topskip42\p@}{\topskip14\p@}{}{}
\patchcmd{\@maketitle}{\dimen@34\p@}{\dimen@16\p@}{}{}
\patchcmd{\@setauthors}{\@topsep30\p@}{\@topsep22\p@}{}{}
\patchcmd{\abstract}{\leftmargin3pc}{\leftmargin1pc}{}{}
\patchcmd{\@setabstracta}{\skip@20\p@}{\skip@14\p@}{}{}
\makeatother
\usepackage[hidelinks,allbordercolors={0 0 0},pdfhighlight=/N,
            pdfencoding=auto,bookmarksnumbered]{hyperref}
\usepackage{bookmark,microtype}
\DeclareMicrotypeSet*[expansion]{textonly}{encoding=T1}
\usepackage[a4paper,left=2.7cm,right=2.7cm,top=2.5cm,bottom=2.5cm]{geometry}
\mathtoolsset{showonlyrefs}
\numberwithin{equation}{section}
\newtheorem{theorem}{Theorem}[section]
\newaliascnt{proposition}{theorem}
\newtheorem{proposition}[proposition]{Proposition}
\aliascntresetthe{proposition}
\newaliascnt{lemma}{theorem}
\newtheorem{lemma}[lemma]{Lemma}
\aliascntresetthe{lemma}
\newcommand{\R}{\mathbb{R}}
\allowdisplaybreaks[1]
\newcommand{\runningtitle}{The P\'olya--Szeg\H{o} conjecture}
\title[\runningtitle]{Proof of the P\'olya--Szeg\H{o} Capacity-Area Conjecture}
\thanks{The authors were supported by NSFC grant No.~11831005 and NSFC-FWO W2521103.}

\author{Daguang Chen}
\email{dgchen@tsinghua.edu.cn}
\author{Hao Liu}
\email{hao-liu25@mails.tsinghua.edu.cn}
\address{Department of Mathematical Sciences, Tsinghua University, Beijing 100084, P. R. China.}

\hypersetup{pdfauthor={Daguang Chen, Hao Liu},
 pdftitle={Proof of the P\'olya--Szeg\H{o} Capacity-Area Conjecture},
 pdfsubject={Newtonian capacity of convex bodies and plates},
  pdfkeywords={Newtonian capacity, surface area, P\'olya--Szeg\H{o} conjecture,
  convex bodies, mixed area measures}}
\begin{document}

\linespread{1.04}\selectfont

\begin{abstract}
We resolve the longstanding P\'olya--Szeg\H{o} conjecture~\cite{PS51}: for every
compact convex set \(K \subset \R^3\) of affine dimension at least two,
its electrostatic capacity \(C(K)\)
and surface area \(S(K)\) satisfy
\[
 \frac{C(K)^2}{S(K)} \ge \frac{2}{\pi^3},
\]
with equality if and only if \(K\) is a planar circular disk. In fact, we
establish a quantitative improvement involving the volume \(V(K)\) that is
strict whenever \(V(K) > 0\). The proof combines mixed area inequalities,
nested planar cuts of the equipotential bodies compared with those of the
unit ball \(\mathbb{B}^3\), and flux conservation; the planar equality case
is settled directly by polarization.
\end{abstract}

\maketitle


\section{Introduction}\label{sec:intro}

In their 1951 monograph \emph{Isoperimetric Inequalities in Mathematical
Physics}, P\'olya and Szeg\H{o}~\mbox{\cite[\S1.18, p.~12]{PS51}} considered the
problem of minimizing the ratio of the electrostatic capacity \(C\) to the
square root of the surface area \(S\) among convex solids in \(\R^3\), and
wrote: ``We conjecture that the ratio \(C/S^{1/2}\) becomes a minimum for
the circular disk.'' On the same page they recorded the equivalent
inequality
\begin{equation}\label{eq:ps-conj}
 \frac{C(K)^2}{S(K)} \ge \frac{2}{\pi^3},
\end{equation}
which stands in sharp contrast to the fixed-volume case, where the ball
minimizes capacity~\mbox{\cite[\S5.5]{BDL}}. We prove the conjectured inequality
\eqref{eq:ps-conj} below, together with a quantitative lower bound
involving the volume and a complete characterization of the cases of
equality.

To state our result precisely, let \(K \subset \R^3\) be a compact convex
set of affine dimension at least two. Following standard convex-geometric
notation (see, e.g.,~\cite{Schneider14}), we write \(V(K)\) for its volume,
\(\mathcal{H}^2\) for two-dimensional Hausdorff measure, and \(\mathbb{B}^3\) and
\(\mathbb{S}^2\) for the closed unit ball and unit sphere in \(\R^3\), respectively.
We define the surface area of \(K\) by
\[
 S(K) =
 \begin{cases}
  \mathcal{H}^2(\partial K), & \operatorname{int} K \ne \varnothing,\\[2pt]
  2\mathcal{H}^2(K), & K \text{ is planar},
 \end{cases}
\]
so that both faces of a flat plate are counted. We normalize capacity
to give the unit ball capacity one. Thus we divide the variational
capacity denoted by \(\operatorname{Cap} K\) in~\mbox{\cite[\S1]{FZ}}
by \(4\pi\) and set
\[
 C(K) = \frac{1}{4\pi}
 \inf_{\substack{f \in C_c^\infty(\R^3)\\ f \ge 1 \ \mathrm{on}\ K}}
 \int_{\R^3} |\nabla f|^2 \, dx.
\]
For the ball \(a\mathbb{B}^3\) and a planar disk \(D\) of radius \(a>0\),
scaling gives \(C(a\mathbb{B}^3)=a\),
\(C(D)=2a/\pi\), and \(S(D)=2\pi a^2\)~\mbox{\cite[pp.~765, 773]{CFG}}. The
fixed-area formulation of the conjecture~\mbox{\cite[\S2.3]{XiaoYau17}} is
therefore
\[
 C(K) \ge C(D) = \sqrt{\frac{2S(K)}{\pi^3}}
 \qquad \text{whenever } S(K) = S(D).
\]
The stronger assertion that equality
holds if and only if \(K\) is a planar circular disk appears in~\mbox{\cite[Conj.~2]{CFG}},
\mbox{\cite[\S1]{FGP}}, and~\mbox{\cite[Conj.~1.1]{FZ}}.

The planar problem has a longer history. Rayleigh~\mbox{\cite[\S306, p.~179]{Rayleigh}}
conjectured that among apertures of fixed area, only the circular aperture
minimizes conductivity. P\'olya and Szeg\H{o}~\mbox{\cite[\S7.3, p.~157]{PS51}}
proved the equivalent plate inequality by symmetrization. P\'olya
restated it in~\mbox{\cite[pp.~186--187]{Polya54}}.
One can also obtain the inequality by applying
two-dimensional Steiner symmetrization inside an outer
ball~\mbox{\cite[Thm.~7.5]{Sarvas}} and letting the
radius tend to infinity. Crasta, Fragal\`a and Gazzola
record the equality characterization in~\mbox{\cite[Thm.~3]{CFG}}.
In Section~\ref{sec:path} we give a direct proof for convex plates.
We use two-point polarization~\cite{BrockSolynin} and recover reflection
symmetry from the traces of harmonic functions. For a related reflection
alternative up to sets of capacity zero for connected condensers of positive capacity, see
Betsakos and Pouliasis~\mbox{\cite[Cor.~2.9]{BetsakosPouliasis}}.

Two results on capacity in \(\R^3\) are Borell's Brunn--Minkowski
inequality for convex bodies~\cite{Borell},
\[C(K+L) \ge C(K) + C(L),\]
and Jerison's solution of the capacitary Minkowski
problem~\mbox{\cite[p.~4, after Thm.~0.8]{Jerison}}. If a finite positive measure on
\(\mathbb{S}^2\) has zero first moment and its support lies in no great
circle, then a positive multiple of the measure is the capacitary
measure of a convex body, unique up to translation and dilation.
For \(p\)-capacity with \(1<p<n\), Colesanti et al.~\mbox{\cite[Thms.~1.2--1.3]{CNS}}
proved uniqueness up to translation (and dilation when \(p=n-1\)), and
obtained existence under additional assumptions for \(1<p<2\).

For \(V(K)>0\), Xiao's inequality~\mbox{\cite[Thm.~2.1, (2.4)]{Xiao17}}
with \(n=3\) and \(p=2\) gives, on setting \(r = \sqrt{S(K)/(4\pi)}\),
\[
 \frac{3r}{4C(K)} + \frac{3V(K)}{4S(K)r} \le 1,
\]
which implies the lower bound
\[
 \frac{C(K)^2}{S(K)} \ge \frac{9}{64\pi}.
\]
The positive volume term makes this last bound strict, and
\(9/(64\pi)<2/\pi^3\). For fixed \(p=2\), equality in the two-term
inequality holds precisely for balls, by Li and
Xiong~\mbox{\cite[Thm.~12 and Rem.~15]{LiXiong22}}. Their result extends
the inequality to anisotropic \(p\)-capacity in \(\R^n\) for
\(n\ge3\) and \(1<p<n\), with equality precisely for translates and
dilates of the Wulff body. Xia and Yin~\mbox{\cite[Thm.~1.1]{XiaYin22}}
obtained related estimates involving anisotropic mean curvature.
In hyperbolic space, Jin, Wan, and Xiao~\mbox{\cite[Thm.~2.1]{JinWanXiao26}}
bounded the \(p\)-capacity from above in terms of the quermassintegral
\(W_{n-1}\) for compact domains with smooth strictly convex boundary.
In \(\R^3\), Jin~\mbox{\cite[Thm.~1.2, (1.6)--(1.7)]{Jin26}} proved
\eqref{eq:ps-conj} for smooth bounded convex domains under a pinching
condition on the positive Gauss curvature of the boundary.

A separate line of research has addressed the existence and geometric
structure of minimizers of the P\'olya--Szeg\H{o} functional
\(C/\sqrt{S}\). Crasta, Fragal\`a, and Gazzola~\mbox{\cite[Thm.~4]{CFG}}
showed that a minimizer exists among compact convex sets. Fragal\`a,
Gazzola, and Pierre~\mbox{\cite[Thms.~5--7]{FGP}} then established strict local
minimality of the disk under certain perturbations, as well as strict
minimality along every Minkowski segment joining a disk to a ball.
Further progress came from ruling out solid minimizers through boundary
regularity: Bucur, Fragal\`a, and Lamboley~\cite[Thm.~4.5 and Rem.~4.6]{BFL}
excluded any minimizer whose boundary contains a relatively open \(C^3\)
patch of positive Gauss curvature, while Fusco and Zhong~\mbox{\cite[Thm.~1.6]{FZ}}
ruled out local minimizers whenever the singular boundary points and the
normals with multiple contact points each form an \(\mathcal{H}^1\)-null
set and the union of the corresponding contact faces is closed. In a
similar spirit, R.~Zhang and N.~Zhang~\mbox{\cite[Cor.~1.3]{ZZ}} showed
that the presence of a positive definite Alexandrov Hessian at even a
single point of a local convex boundary graph precludes local minimality.
For \(D+\varepsilon\mathbb{B}^3\) the shape factor
\(C/\sqrt{S/(4\pi)}\) tends to the conjectured infimum
\(2\sqrt{2}/\pi\) as \(\varepsilon\to0\)~\cite{BMM}.
Numerical work of Chow and Yovanovich~\cite{CY82} suggested a minimum
near \(0.9\) at the disk. For capacity approximations see also
Fragal\`a~\mbox{\cite[p.~1023]{OWR}}.

In view of the existence theorem and the solution of the planar case, the
P\'olya--Szeg\H{o} conjecture with uniqueness reduces to excluding solid minimizers
as in~\mbox{\cite[Conj.~1.4]{FZ}}. Equivalently, it suffices to show that
\[
 C(K) > C(D) \qquad \text{whenever } S(K) = S(D) \text{ and } V(K) > 0.
\]
Our main theorem establishes this strict inequality in a quantitative form
depending on the normalized volume
\[
 k(K) = \frac{3\sqrt{2\pi}\,V(K)}{S(K)^{3/2}}
\]
and the constant
\[
 \gamma = \frac{12}{\pi^2}\left(1 - \log 2 - \frac{3\pi}{32}\right).
\]
By the classical isoperimetric inequality~\cite{Schneider14},
\[
 36\pi V(K)^2 \le S(K)^3,
\]
we have \(0 \le k(K) \le 1/\sqrt{2}\); moreover, Lemma~\ref{lem:endpoint}
below verifies that \(\gamma > 0\).

\begin{theorem}\label{thm:main}
For every compact convex set \(K \subset \R^3\) of affine dimension at
least two,
\begin{equation}\label{eq:main}
 C(K) \ge \sqrt{\frac{2S(K)}{\pi^3}}
     + \frac{\gamma}{(1 - k(K)/4)^2}\,\frac{V(K)}{S(K)}.
\end{equation}
In particular,
\[
 C(K) \ge \sqrt{\frac{2S(K)}{\pi^3}} + \gamma\,\frac{V(K)}{S(K)}
\]
and
\[
 \frac{C(K)^2}{S(K)} \ge \frac{2}{\pi^3}.
\]
All three inequalities are strict whenever \(V(K) > 0\), and equality in
any one of them holds if and only if \(K\) is a planar circular disk.
\end{theorem}

\medskip
\noindent\textit{Main ideas of the proof.}
The field of a disk~\cite[proof of Lemma~13]{FGP} suggests a weight
for Xiao's flux estimate~\cite{Xiao17}. For a solid polytope \(K\),
we cut each equipotential body by planes parallel to the facets \(F_i\)
of \(K\), prescribing areas \(r^2\mathcal{H}^2(F_i)\) by adapting the variational
argument in~\cite{Klain}. We prove that the cuts are nested and assign to each
boundary point the supremum \(\rho\) of the scales at which it remains
in the cut. Mixed area measures compare the loss of exposed area with
that on the unit ball. Minimizing over \(b\) cancels the contribution
of the moving planes, and the weight \((b^2-\rho^2)^{-1/2}\) yields the
volume correction in \eqref{eq:main}.

\medskip
\noindent The paper is organized as follows.
Sections~\ref{sec:cuts} and~\ref{sec:ball} construct the cuts and
compare exposed areas. Section~\ref{sec:path} proves the theorem,
including planar rigidity. Appendices~\ref{app:secant}--\ref{app:scalar}
treat the last cut, the unit ball, and the scalar estimates, respectively.

\section{Mixed areas and nested cuts}\label{sec:cuts}

Throughout this paper a \emph{convex body} means a compact convex set in
\(\R^3\) with nonempty interior; for standard notions from the
Brunn--Minkowski theory we refer to~\cite{Schneider14}. For a convex body
\(D\), its support function is
\[
 h_D(v) = \max_{x \in D}\ x \cdot v, \qquad (v \in \mathbb{S}^2),
\]
and its surface area measure \(S(D, \cdot)\) is the pushforward of
\(\mathcal{H}^2\) on \(\partial D\) under the almost everywhere defined
outer unit normal (see~\mbox{\cite[Thm.~4.2.3]{Schneider14}}). The measure
\(S(D, \cdot)\) has total mass \(S(D)\) and is balanced~\cite[(5.30)]{Schneider14}:
\[
 \int_{\mathbb{S}^2} v \, dS(D, v) = 0.
\]
Unless indicated otherwise, all integrals with respect to area measures are
taken over the unit sphere \(\mathbb{S}^2\).

Given convex bodies \(D, F, G\), let \(S(D, F, \cdot)\) denote the mixed
area measure of \(D\) and \(F\), normalized so that
\(S(D, D, \cdot) = S(D, \cdot)\). From the standard theory of mixed
volumes~\cite[Thm.~5.1.7, (5.18)--(5.19)]{Schneider14}
(see also~\cite[(14), (15), (19)]{Gardner} and~\mbox{\cite[Lemma~3.2]{SvH}}), we have
\begin{align}
 \left.\frac{d}{dt} V(D + tF)\right|_{t=0+}
   &= \int h_F \, dS(D, v) \ge 3V(D)^{2/3}V(F)^{1/3}, \label{eq:mink}\\
 S(D + tF, \cdot) &= S(D, \cdot) + 2tS(D, F, \cdot) + t^2 S(F, \cdot),
   \qquad t \ge 0. \label{eq:mixed}
\end{align}
By Minkowski's first inequality~\mbox{\cite[Thm.~7.2.1]{Schneider14}}, equality
holds in \eqref{eq:mink} precisely when \(F = x + aD\) for some
\(x \in \R^3\) and \(a > 0\); in particular,
\[\int h_D \, dS(D, v) = 3V(D). \]
Moreover, the mixed volume representation
(see~\mbox{\cite[Thm.~5.1.7]{Schneider14}} and~\cite[(14.21)--(14.23)]{SW})
yields the basic
symmetry and balance properties
\begin{gather*}
 S(D, F, \cdot) = S(F, D, \cdot) \ge 0, \qquad
 \int v \, dS(D, F, v) = 0, \\
 \int h_G \, dS(D, F, v) = \int h_F \, dS(D, G, v).
\end{gather*}
In our comparison arguments we shall repeatedly rely on two consequences
of these identities:
\begin{align}
 S(D, F, \{v\}) &\ge \sqrt{S(D, \{v\}) S(F, \{v\})},
                                  \qquad (v \in \mathbb{S}^2), \label{eq:face}\\
 \int h_G \, \bigl(dS(F, v) - dS(D, v)\bigr)
 &= \int (h_F - h_D) \, \bigl(dS(F, G, v) + dS(D, G, v)\bigr). \label{eq:difference}
\end{align}
To verify \eqref{eq:face}, recall that
\[
 S(D, \{v\}) = \mathcal{H}^2\{x \in D : x \cdot v = h_D(v)\}.
\] Since
the linear functional \((x+y) \cdot v\) attains its maximum on \(D \times F\)
precisely when \(x \cdot v\) and \(y \cdot v\) attain their respective
maxima, the exposed faces in direction \(v\) are Minkowski
additive~\mbox{\cite[Thm.~1.7.5(c)]{Schneider14}} (see also~\mbox{\cite[Lemma~3.6]{SvH}}).
If either face has zero area, \eqref{eq:face} is trivial; otherwise,
translating both faces into \(v^\perp\) and applying the planar
Brunn--Minkowski inequality~\cite[(4)]{Gardner} gives
\[
 \sqrt{S(D+F, \{v\})} \ge \sqrt{S(D, \{v\})} + \sqrt{S(F, \{v\})}.
\]
Squaring this inequality and expanding \(S(D+F, \{v\})\) by means of
\eqref{eq:mixed} immediately yields \eqref{eq:face}. Identity
\eqref{eq:difference} follows directly from the symmetry of the mixed
volume integral, since the cross terms cancel.

We now introduce a family of nested cuts of a smooth strictly convex body
by planes parallel to the facets of a fixed solid polytope \(K\).
In Sections~\ref{sec:cuts} and~\ref{sec:ball}, in the proof for normalized
polytopes in Section~\ref{sec:path}, and in Appendices~\ref{app:secant}
and~\ref{app:ball}, we take
\(S(K)=2\pi\) by homogeneity, so that
\[
 k = k(K) = \frac{3V(K)}{2\pi}.
\]
Let \(F_1, \ldots, F_N\) denote the facets of \(K\), and let
\(v_1, \ldots, v_N \in \mathbb{S}^2\) be their corresponding outer unit normals.
For a vector \(p = (p_1, \ldots, p_N) \in \R^N\) of plane heights, we
define the polyhedral region and its mean height by
\[
 \Pi(p) = \bigcap_{i=1}^N \{x \in \R^3 : v_i \cdot x \le p_i\}, \qquad
 \sigma(p) = \frac{1}{2\pi} \sum_{i=1}^N p_i \mathcal{H}^2(F_i).
\]
Because the surface area measure \(S(K, \cdot)\) is balanced, the mean
height \(\sigma\) is translation invariant. When the planes support \(K\),
the divergence theorem gives \(\sigma(p) = 3V(K)/(2\pi) = k\). Taking \(F = \mathbb{B}^3\) (for which \(h_{\mathbb{B}^3} \equiv 1\)) in
\eqref{eq:mink} gives \(2\pi \ge 3V(K)^{2/3}(4\pi/3)^{1/3}\), and hence
\[
 0 < k \le \frac{1}{\sqrt{2}}.
\]

The choice of functional reflects the first variation of volume with
respect to a plane height. In the variational solution of the Minkowski
problem, one minimizes a weighted sum of heights subject to a volume
constraint~\mbox{\cite[proof of Thm.~4]{Klain}}. Here the planes cut a
fixed body \(L\). The coefficient of \(p_i\) in the linear cost
\(2\pi r^2\sigma(p)\) is precisely the desired area
\(r^2\mathcal{H}^2(F_i)\). The cubic term makes the expression in
brackets vanish when the planes support \(rK\) and \(rK\subset L\).
For a smooth strictly convex body \(L\) and \(r\ge0\), we set
\begin{equation}\label{eq:W}
 W_L(r) = \max\left\{0,\ \sup_{\sigma(p) \ge kr}
 \bigl[V(L \cap \Pi(p)) - 2\pi r^2 \sigma(p) + 2r^3 V(K)\bigr]\right\}.
\end{equation}
The basic monotonicity and optimality properties of this family of cuts
are summarized in the following lemma.

\begin{lemma}\label{lem:nesting}
There exists \(R = R_L \in (0,\infty)\) such that \(W_L(r) > 0\) if and
only if \(0 \le r < R\). On \([0,R]\) we may choose maximizing heights
\(p_L(r)\) that are coordinatewise nonincreasing, right continuous on
\([0,R)\), and left continuous at \(R\). At \(r=0\) the planes support
\(L\); at each \(r \in [0,R]\), the face of \(L \cap \Pi(p_L(r))\) lying
in the \(i\)-th plane has area \(r^2 \mathcal{H}^2(F_i)\), and moreover
\begin{equation}\label{eq:cuts}
 \sigma(p_L(r)) \ge kR, \qquad
 W_L(r) = 4\pi \int_r^R \tau\bigl(\sigma(p_L(\tau)) - k\tau\bigr)\,d\tau.
\end{equation}
\end{lemma}

\begin{proof}
Suppose \(p\) is a competitor in \eqref{eq:W} for which the bracket is
positive, so that \(V(L \cap \Pi(p)) > r^3 V(K)\). Replacing \(p_i\) by
the tighter supporting heights \(p_i' = h_{L \cap \Pi(p)}(v_i)\) leaves
the cut \(L \cap \Pi(p)\) unchanged, and Minkowski's inequality
\eqref{eq:mink} implies
\begin{equation}\label{eq:cubic}
 3rV(K) < 3V(K)^{2/3} V(L \cap \Pi(p))^{1/3}
       \le 2\pi \sigma(p') \le 2\pi \sigma(p).
\end{equation}
Tightening the planes thus preserves feasibility and cannot decrease
the bracket. To compute \(W_L\) we maximize the following function of \(p\)
on the fixed compact set
\[
 -h_L(-v_i) \le p_i \le h_L(v_i) \quad (1 \le i \le N), \qquad
 \sigma(p) \ge 0.
\]
Use the positive part of the bracket when \(\sigma(p)\ge kr\)
and zero otherwise.
The cut volume varies continuously with \(p\) by dominated convergence
off the finitely many limiting planes. At \(\sigma(p)=kr\), an empty
cut or a cut without interior has zero volume. For a cut with interior
we use \eqref{eq:mink} with \(D=K\) and \(F=L\cap\Pi(p)\), noting that
\(h_F(v_i)\le p_i\). In either case
\[
 V(L \cap \Pi(p)) \le \frac{(2\pi\sigma(p))^3}{27V(K)^2} = r^3 V(K),
\]
so this extension by zero is continuous. For each fixed \(p\), the
extended function is piecewise polynomial in \(r\). On a positive
piece, completing the square gives
\[
 -\frac{\pi\sigma(p)^2}{k}
 \le \partial_r \bigl[-2\pi r^2 \sigma(p) + 2r^3 V(K)\bigr]
 = -4\pi r\bigl(\sigma(p) - kr\bigr) \le 0.
\]
The lower bound is uniform in \(p\) on the compact set above.
Consequently, \(W_L\) is Lipschitz continuous and nonincreasing, with
\(W_L(0) = V(L)\) and \(W_L(r) = 0\) whenever \(r^3 V(K) \ge V(L)\). Setting
\(R = \sup\{r \ge 0 : W_L(r) > 0\}\), we have \(R \in (0,\infty)\) and
\(W_L(r) > 0\) precisely for \(0 \le r < R\).

For any cut with nonempty interior, slicing perpendicular to \(v_i\)
and using the continuity verified below gives
\[
 \partial_{p_i} V(L \cap \Pi(p)) = \mathcal{H}^2(E_i(p)), \qquad
 E_i(p) = \{x \in L \cap \Pi(p) : v_i \cdot x = p_i\}.
\]
To verify that the face areas vary continuously with \(p\), identify the
moving plane \(\{v_i \cdot x = p_i\}\) with \(v_i^\perp\) by
translation. If \(v_j = -v_i\) for some \(j\), then \(p_i + p_j > 0\)
because the cut has interior, and this strict separation persists under
small perturbations of the heights. Each nonparallel cutting plane
meets the \(i\)-th plane in a line. The intersection of the \(i\)-th
plane with \(\partial L\) has area zero by strict convexity. Dominated
convergence applied to the translated face indicators therefore yields
continuity of \(\mathcal{H}^2(E_i(p))\). In particular, varying \(p_i\)
alone changes the volume by the signed integral of these areas over
the intervening heights. Now let \(p\) maximize \eqref{eq:W} for
\(0<r<R\). In the original problem the only constraint is
\(\sigma(p)\ge kr\), strict by \eqref{eq:cubic}. Hence the first-order
optimality conditions read
\[
 \mathcal{H}^2(E_i(p)) = 2\pi r^2 \partial_{p_i}\sigma(p) = r^2 \mathcal{H}^2(F_i)
 \qquad (1 \le i \le N).
\]
Furthermore, for fixed \(p\) the bracket touches \(W_L\) from below at
\(r\), which gives
\[
 W_L'(r) = -4\pi r\bigl(\sigma(p) - kr\bigr)
\]
at every point of differentiability of \(W_L\).

Next we verify the coordinatewise monotonicity of maximizers. Let
\(p^{(1)}\) and \(p^{(2)}\) be maximizers at \(0 < r_1 < r_2 < R\),
respectively, and set \(q_i = \max\{p_i^{(2)} - p_i^{(1)}, 0\}\). For
any \(t \in (0,1)\) we have
\(p^{(1)} + tq \ge (1-t)p^{(1)} + tp^{(2)}\) coordinatewise, with
equality in coordinate \(i\) whenever \(q_i > 0\). For such an index
\(i\), convexity and the planar Brunn--Minkowski inequality imply
\[
 \begin{aligned}
 E_i(p^{(1)} + tq) &\supset (1-t)E_i(p^{(1)}) + tE_i(p^{(2)}),\\
 \mathcal{H}^2\bigl(E_i(p^{(1)} + tq)\bigr)
 &\ge \bigl((1-t)r_1 + tr_2\bigr)^2 \mathcal{H}^2(F_i).
 \end{aligned}
\]
The cuts along this path contain the initial cut, so they have
interior, and the heights remain feasible at \(r_1\).
If \(q\ne0\), the derivative with respect to \(t\) of the bracket
in \eqref{eq:W} at scale \(r_1\) is, for \(0<t<1\),
\[
 \sum_{q_i > 0} q_i \bigl[\mathcal{H}^2\bigl(E_i(p^{(1)} + tq)\bigr) - r_1^2\mathcal{H}^2(F_i)\bigr] > 0,
\]
whereas the derivative at \(t=0\) is zero. Integrating over
\(0<t<1\) contradicts maximality at \(t=0\). Hence \(q=0\), or
\(p^{(2)}\le p^{(1)}\).

Finally, select a maximizer \(p(s)\) for each \(s \in (0,R)\) and define
coordinatewise
\[
 p_L(r) = \sup_{r < s < R} p(s) \quad (0 \le r < R), \qquad
 p_L(R) = \inf_{0 < s < R} p(s).
\]
By construction, \(p_L\) is coordinatewise nonincreasing, right
continuous on \([0,R)\), and left continuous at \(R\).
The constraint is closed. By continuity of \(W_L\) and the bracket
in \eqref{eq:W}, the limiting heights are feasible and the bracket
itself equals \(W_L(r)\), including at \(R\). At the endpoints we obtain
\[
 V(L \cap \Pi(p_L(0))) = V(L)
 \qquad \text{and} \qquad
 V(L \cap \Pi(p_L(R))) \ge R^3 V(K) > 0.
\]
Thus both limiting cuts have interior, so continuity of the face areas
preserves the prescribed areas also at the endpoints. The first equality
forces \((p_L(0))_i = h_L(v_i)\) for every \(i\), while the second
inequality and \eqref{eq:mink} give
\[
 \sigma(p_L(r)) \ge \sigma(p_L(R)) \ge kR.
\] Integrating
\(W_L'\) from \(r\) to \(R\) yields \eqref{eq:cuts} and completes the
proof.
\end{proof}

The cuts also illustrate a contact condition familiar from optimization
inside a prescribed convex body. In the internal Urysohn problem with
flattening, the optimality condition includes a measure supported on
directions of contact with the outer body~\mbox{\cite[Thm.~4.6]{Kutateladze}}.
Here Lemma~\ref{lem:nesting} gives a concrete decomposition. For
\(D=L\cap\Pi(p_L(r))\), the planar faces contribute \(r^2 S(K,\cdot)\)
to \(S(D,\cdot)\). Outside the cutting planes, the exposed part of
\(\partial L\) has the same outer normal for \(D\) and \(L\).
The plane sections of \(\partial L\) have area zero. Thus the remaining
measure is supported on the closed set of directions \(v\) for which
\(h_D(v)=h_L(v)\). We will use this decomposition at the last cut.

From the definition \eqref{eq:W} and the translation invariance of
\(\sigma\), both \(W_L\) and \(R_L\) are monotone with respect to set
inclusion and obey the scaling relations
\begin{equation}\label{eq:scaling}
 W_{aL + x}(ar) = a^3 W_L(r), \qquad R_{aL + x} = a R_L
 \qquad (a > 0,\ x \in \R^3).
\end{equation}

\section{Comparison with the unit ball}\label{sec:ball}

For each smooth strictly convex body \(L\), fix a family of maximizing
heights \(p_L(r)\) as given by Lemma~\ref{lem:nesting}. We refer to
\(L \cap \Pi(p_L(r))\) as the \emph{cut at \(r\)} and to
\(\partial L \cap \Pi(p_L(r))\) as its exposed surface. Setting
\(R = R_L\), we assign to each boundary point \(x \in \partial L\) its
cut-off radius
\[
 \rho(x) = \sup\{r \in [0,R] : x \in \Pi(p_L(r))\}.
\]
For each fixed \(r\in[0,R)\), the first identity below holds up to
a set of \(\mathcal{H}^2\)-measure zero that may depend on \(r\).
The second identity holds pointwise.
\begin{equation}\label{eq:tail}
 \begin{aligned}
 \{\rho > r\} &= \partial L \cap \Pi(p_L(r)) && (0 \le r < R),\\
 \{\rho = R\} &= \partial L \cap \Pi(p_L(R)).
 \end{aligned}
\end{equation}
Indeed, by nesting, \(\{\rho>r\}\) is the union of
\(\partial L\cap\Pi(p_L(s))\) over rational \(s\in(r,R)\), so \(\rho\)
is measurable. This union lies in \(\partial L\cap\Pi(p_L(r))\).
If \(x\in\partial L\) and all the inequalities \(v_i\cdot x<(p_L(r))_i\) are strict at \(x\),
then right continuity keeps \(x\) in the cut for some \(s>r\).
For this \(r\), the possible exceptions therefore lie on finitely
many cutting planes, each of which meets \(\partial L\) in a set of
area zero by strict convexity. Finally, a point with \(\rho(x)=R\)
belongs to every cut with parameter less than \(R\). Left continuity
of \(p_L\) at \(R\) and the closed inequalities defining \(\Pi\) place
it in the last cut, and the converse follows from the definition of
\(\rho\). In the special case \(L=\mathbb{B}^3\), we abbreviate the cut at \(s\) by
\[
 Y_s = \mathbb{B}^3 \cap \Pi(p_{\mathbb{B}^3}(s))
 \qquad (0 \le s \le R_{\mathbb{B}^3}).
\]

\begin{proposition}\label{prop:loss}
For every increasing homeomorphism \(s\) of \([0,R]\) onto
\([0,R_{\mathbb{B}^3}]\) and every nonnegative function \(g \in C^1[0,R]\),
\begin{equation}\label{eq:loss}
 \begin{aligned}
 \frac{1}{4\pi} \int_{\partial L} g(\rho)\, d\mathcal{H}^2
 &\ge \int_0^R r g(r)\bigl(\sigma(p_{\mathbb{B}^3}(s(r))) - ks(r)\bigr)\, dr\\
 &\quad + \int_0^R \bigl(\sigma(p_L(r)) - kr\bigr)\,
       d\bigl(r s(r) g(r)\bigr),
 \end{aligned}
\end{equation}
where the second integral on the right is understood in the Stieltjes
sense.
\end{proposition}

To control the exposed surface area remaining at the terminal cut
\(r = R\), we shall appeal to the following volume comparison lemma,
whose proof is deferred to Appendix~\ref{app:secant}.

\begin{lemma}\label{lem:support}
For any convex body \(G\), define
\[
 \Delta(G) = V(G) - V(K) - \int (h_G - h_K)\, dS(K, v).
\]
Suppose that a convex body \(D\) satisfies \(\Delta(D) = 0\),
\(V(D) > V(K)\), and \(\tau = S(D, \cdot) - S(K, \cdot) \ge 0\). Then for
every convex body \(G\) with \(V(G) > V(K)\) and \(\Delta(G) > 0\),
\begin{equation}\label{eq:secant}
 \int h_G \, d\tau \ge \int h_D \, d\tau = 2\bigl(V(D) - V(K)\bigr).
\end{equation}
\end{lemma}

\begin{proof}[Proof of Proposition~\ref{prop:loss}]
Let \(F \supset D\) denote the cuts of \(L\) at parameters
\(0 < r_1 < r_2 < R\), respectively. Fix \(\tau \in (0, R_{\mathbb{B}^3})\). The
planar faces of \(F\) and \(D\) contribute
\(2\pi r_1^2 \sigma(p_{\mathbb{B}^3}(\tau))\) and \(2\pi r_2^2 \sigma(p_{\mathbb{B}^3}(\tau))\),
respectively, to the integrals of \(h_{Y_\tau}\) against their surface area
measures. Moreover, the exposed surfaces are nested with the same outer
normals, and \(h_{Y_\tau} \le 1\) since \(Y_\tau \subset \mathbb{B}^3\). By
\eqref{eq:face} and the face area identities of Lemma~\ref{lem:nesting},
\[
 S(F, Y_\tau, \{v_i\}) + S(D, Y_\tau, \{v_i\})
 \ge \tau(r_1 + r_2)\mathcal{H}^2(F_i)
 \qquad (1 \le i \le N).
\]
Since \(h_F \ge h_D\), retaining only these atoms in
\eqref{eq:difference} yields
\[
 \begin{aligned}
 &\mathcal{H}^2\{r_1 < \rho \le r_2\}
   - 2\pi(r_2^2 - r_1^2)\sigma(p_{\mathbb{B}^3}(\tau))\\
 &\qquad \ge \int h_{Y_\tau}\,\bigl(dS(F, v) - dS(D, v)\bigr)
   = \int (h_F - h_D)\,\bigl(dS(F, Y_\tau, v) + dS(D, Y_\tau, v)\bigr)\\
 &\qquad \ge 2\pi \tau(r_1 + r_2)\bigl(\sigma(p_L(r_1)) - \sigma(p_L(r_2))\bigr).
 \end{aligned}
\]

Now take a partition of a compact subinterval \([a,b] \subset (0,R)\). On
each subinterval \((r_1, r_2]\), choose \(\tau = s(r_1)\) and multiply the
preceding inequality by \(g(r_1)/(4\pi)\). Summing over the partition and
letting the mesh tend to zero gives
\[
 \begin{aligned}
 \frac{1}{4\pi} \int_{\{a < \rho \le b\}} g(\rho)\, d\mathcal{H}^2
 &\ge \int_a^b r g(r)\sigma\bigl(p_{\mathbb{B}^3}(s(r))\bigr)\, dr\\
 &\quad - \int_{(a,b]} r s(r) g(r)\, d\bigl[\sigma(p_L(r))\bigr].
 \end{aligned}
\]
Here \(d[\sigma(p_L)]\) assigns to \((r_1,r_2]\) the increment of
the right-continuous mean height. The step weights in its sums
converge uniformly to \(r s(r)g(r)\), and
\(\sigma(p_{\mathbb{B}^3}(s(r)))\) is monotone, hence Riemann integrable.
The function \(r s(r)g(r)\) is continuous and of bounded variation,
so its Stieltjes measure has no atoms, even if \(s\) is singular.
Thus integration by parts has no jump correction.
By \eqref{eq:tail} at zero, \(\mathcal H^2\{\rho=0\}=0\).
Letting \(a\downarrow0\) and \(b\uparrow R\), and using left
continuity of \(p_L\) at \(R\), we get
\[
 \begin{aligned}
 \frac{1}{4\pi} \int_{\{\rho < R\}} g(\rho)\, d\mathcal{H}^2
 &\ge \int_0^R r g(r)\sigma\bigl(p_{\mathbb{B}^3}(s(r))\bigr)\, dr\\
 &\quad + \int_0^R \sigma(p_L(r))\, d\bigl(r s(r) g(r)\bigr)
        - R R_{\mathbb{B}^3} g(R) \sigma(p_L(R)).
 \end{aligned}
\]
Since \(d(r^2 s g) = r s g\, dr + r\, d(r s g)\), comparing with
\eqref{eq:loss} shows that it remains only to prove the terminal estimate
\begin{equation}\label{eq:terminal}
 \mathcal{H}^2\{\rho = R\} \ge 4\pi R R_{\mathbb{B}^3}\bigl(\sigma(p_L(R)) - kR\bigr).
\end{equation}

If \(\sigma(p_L(R))=kR\), \eqref{eq:terminal} is immediate.
Assume henceforth that \(\sigma(p_L(R))>kR\). For \(0<r\le R\),
the bracket in \eqref{eq:W} equals \(W_L(r)\), and every cutting
plane supports a face of positive area. Using the actual supporting
heights in the definition of \(\Delta\) therefore gives
\[
 \begin{aligned}
 r^3 \Delta\bigl(r^{-1}(L \cap \Pi(p_L(r)))\bigr) &= W_L(r),\\
 V(L \cap \Pi(p_L(r))) - r^3 V(K)
 &= W_L(r) + 2\pi r^2\bigl(\sigma(p_L(r)) - kr\bigr).
 \end{aligned}
\]
Because \(W_L(R) = 0\), the terminal cut rescaled by \(1/R\) has volume
strictly greater than \(V(K)\) and satisfies \(\Delta = 0\). Its planar
faces contribute precisely \(S(K, \cdot)\) to its surface area measure,
while the remaining measure \(\tau\) arises from its exposed surface and
therefore has total mass \(\tau(\mathbb{S}^2) = R^{-2}\mathcal{H}^2\{\rho = R\}\)
by \eqref{eq:tail}. For each \(s \in (0, R_{\mathbb{B}^3})\), the same two
identities applied to \(\mathbb{B}^3\) show that \(\Delta(Y_s/s) > 0\) and
\(V(Y_s/s) > V(K)\). Applying Lemma~\ref{lem:support} to the rescaled
terminal cut of \(L\) and \(G = Y_s/s\), and using the bound
\(h_{Y_s/s} \le 1/s\), we find
\[
 \frac{\mathcal{H}^2\{\rho = R\}}{s R^2}
 \ge \int h_{Y_s/s}\, d\tau
 \ge \frac{4\pi}{R}\bigl(\sigma(p_L(R)) - kR\bigr).
\]
Letting \(s\uparrow R_{\mathbb{B}^3}\) in the two outer expressions
yields \eqref{eq:terminal}. Multiplication by \(g(R)/(4\pi)\)
accounts for the remaining area in \eqref{eq:loss}. Only the interior
cuts of the ball were needed in Lemma~\ref{lem:support}.
\end{proof}

To bound the contribution of the unit ball on the right-hand side of
\eqref{eq:loss}, we estimate the function \(W_{\mathbb{B}^3}\). Let \(M\) be the
unique positive root of
\[
 M^2 = 1 + kM.
\]
Since \(0 < k \le 1/\sqrt{2}\), we have \(1 < M \le \sqrt{2}\).

\begin{lemma}\label{lem:ball}
We have \(R_{\mathbb{B}^3} \le M\) and
\begin{equation}\label{eq:ball}
 W_{\mathbb{B}^3}(s) \le 4\pi \int_s^M \tau\left(\sqrt{1 - (2 - M^2)\tau^2}
 - k\tau\right)\, d\tau \qquad (0 \le s \le M),
\end{equation}
with equality at \(s = 0\).
\end{lemma}

In Appendix~\ref{app:ball} we prove Lemma~\ref{lem:ball} by lifting
the planar faces of \(Y_s\) to spherical patches via inverses of rescaled
Lambert equal-area projections. Disjointness of the patches up to null
sets leads to a differential inequality for \(W_{\mathbb{B}^3}\).

\goodbreak
Consider first the equilibrium potential \(u\) of the unit disk centered
at the origin in \(\{x_3=0\}\), with \(u=1\) on the disk. In this model
\(r\) is the distance to the \(x_3\)-axis and \(\sqrt b\) is the
equatorial semiaxis of the level surface \(u=t\), where \(0<t<1\).
The confocal equation in~\mbox{\cite[proof of Lemma~13, (18)]{FGP}}
with parameter \(b-1>0\) and the integral preceding it give
\[
 \frac{r^2}{b}+\frac{x_3^2}{b-1}=1,\qquad
 t=1-\frac{2}{\pi}\arctan\sqrt{b-1}.
\]
Indeed, \(t=\pi^{-1}\int_{b-1}^{\infty} ds/((1+s)\sqrt{s})\).
See also Maxwell~\cite[Arts.~150--151, (26), (36)--(39)]{Maxwell}.
At fixed \(x\), the negative \(b\)-derivative of the left side of the
first equation is
\[
 \frac{r^2}{b^2}+\frac{x_3^2}{(b-1)^2}
 =\frac{b^2-r^2}{b^2(b-1)}.
\]
The spatial gradient with \(b\) held fixed has length twice the square
root of this quantity. Hence \(|\nabla b|=2b\sqrt{b-1}/\sqrt{b^2-r^2}\).
Since \(|dt/db|=1/(\pi b\sqrt{b-1})\), we obtain
\[
 |\nabla u|=\frac{2}{\pi\sqrt{b^2-r^2}},
\]
and the horizontal component of the unit normal has length
\(r\sqrt{b-1}/\sqrt{b^2-r^2}\).

To compare with Szeg\H{o}'s formula for unit total
charge~\mbox{\cite[\S12(a), (6)]{Szego45}}, take the equal-axis limit
with semiaxes \(\sqrt b,\sqrt b,\sqrt{b-1}\). The distance from the
origin to the tangent plane is \(b\sqrt{b-1}/\sqrt{b^2-r^2}\), so the
unit-charge density is \(1/(4\pi\sqrt{b^2-r^2})\). The flux through
each level surface is \(4\pi\) times the disk capacity \(2/\pi\).
Multiplying the unit-charge density by this flux recovers the field
strength above.

For a general \(L\), we use \(\rho\) in place of the distance to the
axis and take \(b>R_L\) as a free parameter. The horizontal component
in the disk model suggests choosing \(s(r)\) proportional to
\(r/\sqrt{b^2-r^2}\), with \(s(R)=R_{\mathbb{B}^3}\).
After rearrangement, the contribution of the moving planes in
\eqref{eq:loss} becomes the second term on the left of
\eqref{eq:weighted}. This is the \(b\)-derivative of the integral
on the left of \eqref{eq:layer}, which will enter the minimization in
Section~\ref{sec:path}.

\begin{proposition}\label{prop:weighted}
For every \(b > R = R_L\), there exists \(\xi > 0\) such that
\begin{equation}\label{eq:weighted}
 \begin{aligned}
 &\frac{\xi}{4\pi b} \int_{\partial L} \frac{d\mathcal{H}^2}{\sqrt{b^2 - \rho^2}}
 - 2b \int_0^R \frac{r\bigl(\sigma(p_L(r)) - kr\bigr)}
                    {(b^2 - r^2)^2}\, dr\\
 &\qquad \ge
 \int_0^M \frac{\xi^3 s\bigl(\sqrt{1 - (2 - M^2)s^2}
          - ks\bigr)}{(1 + \xi^2 s^2)^{3/2}}\, ds.
 \end{aligned}
\end{equation}
\end{proposition}

\begin{proof}
In Proposition~\ref{prop:loss}, take \(g(r) = (b^2 - r^2)^{-1/2}\) and
\[
 s(r) = \frac{r}{\xi\sqrt{b^2 - r^2}},
 \qquad \text{where} \qquad
 \xi = \frac{R}{R_{\mathbb{B}^3}\sqrt{b^2 - R^2}}.
\]
Then \(s\) maps \([0,R]\) homeomorphically onto \([0, R_{\mathbb{B}^3}]\), and a
direct differentiation yields
\[
 \frac{\xi}{b}\frac{d}{dr}\left(\frac{r s(r)}{\sqrt{b^2 - r^2}}\right)
 = \frac{2br}{(b^2 - r^2)^2}.
\]
Multiplying \eqref{eq:loss} by \(\xi/b\) and substituting
\(r = b\xi s / \sqrt{1 + \xi^2 s^2}\) in the first integral on the right,
we see that the left-hand side of \eqref{eq:weighted} is bounded below by
\[
 \int_0^{R_{\mathbb{B}^3}}
 \frac{\xi^3 s\bigl(\sigma(p_{\mathbb{B}^3}(s)) - ks\bigr)}
      {(1 + \xi^2 s^2)^{3/2}}\, ds.
\]
By \eqref{eq:cuts}, the tail integral from \(s\) to \(R_{\mathbb{B}^3}\) of the
density \(\tau\bigl(\sigma(p_{\mathbb{B}^3}(\tau)) - k\tau\bigr)\) equals
\(W_{\mathbb{B}^3}(s)/(4\pi)\). Extending this density by zero on \((R_{\mathbb{B}^3}, M]\),
Lemma~\ref{lem:ball} states that its tail integrals are bounded above by
those of \(\tau\bigl(\sqrt{1 - (2 - M^2)\tau^2} - k\tau\bigr)\)
on \([0,M]\), with equality of total masses at \(s=0\). An integration by
parts against the decreasing kernel \(\xi^3 (1 + \xi^2 \tau^2)^{-3/2}\)
therefore gives \eqref{eq:weighted}.
\end{proof}

\section{Proof of Theorem~\ref{thm:main}}\label{sec:path}

We continue with the normalized solid polytope \(K\) (\(S(K) = 2\pi\))
of Section~\ref{sec:cuts}. Applying the result of Colesanti et al.~\cite[Thm.~2.12(a), (b), (d)]{CNS}
to \(\operatorname{int} K\) with \(p=2\) and \(n=3\), we obtain the
equilibrium potential \(u\), which is continuous on \(\R^3\), vanishes at
infinity, and satisfies
\[
 u|_K = 1, \qquad 0 < u < 1, \quad \Delta u = 0, \quad |\nabla u| > 0
 \qquad \text{on } \R^3 \setminus K.
\]
For every \(t \in (0,1)\), the superlevel set
\(K_t = \overline{\{u > t\}} = \{u \ge t\}\) is a convex body with smooth
boundary. If a line met \(\partial K_t\) in a nontrivial segment, that
segment would lie in a component of the complement of \(K\) in the line. Every such component is unbounded
by convexity of \(K\). The restriction of \(u\) to the component is
real analytic and would be identically \(t\), contradicting decay at
infinity. Thus \(K_t\) is strictly convex.

Only regularity on intermediate levels is needed to identify the
flux with capacity. By the divergence theorem on a slab bounded by
two such levels, the flux
\[
 I = \int_{\partial K_t} |\nabla u|\, d\mathcal{H}^2
\]
is independent of \(t \in (0,1)\). The coarea formula then yields, for \(0 < s < t < 1\),
\[
 \int_{\{s < u < t\}} |\nabla u|^2\, dx = (t - s)I
 \qquad \text{and} \qquad
 \int_{\R^3 \setminus K} |\nabla u|^2\, dx = I.
\]
For any admissible test function \(f \in C_c^\infty(\R^3)\) with
\(f \ge 1\) on \(K\), Green's identity and the Cauchy--Schwarz inequality
imply
\[
 I \min_{\partial K_t} f
 \le \int_{\partial K_t} f|\nabla u|\, d\mathcal{H}^2
 = \int_{\R^3 \setminus K_t} \nabla u \cdot \nabla f\, dx
 \le I^{1/2} \|\nabla f\|_2.
\]
Since the sets \(K_t\) shrink to \(K\) as \(t \uparrow 1\), we have
\(\liminf_{t \uparrow 1} \min_{\partial K_t} f \ge 1\), whence
\(I \le 4\pi C(K)\). Conversely, for \(0 < s < t < 1\), the function
\(\min\{1, (u - s)_+ / (t - s)\}\) is compactly supported, equals \(1\)
in a neighborhood of \(K\), and has Dirichlet energy \(I/(t - s)\);
mollifying it gives \(4\pi C(K) \le I/(t - s)\), and letting
\(t - s \uparrow 1\) yields \(I = 4\pi C(K)\). Thus the outward normal
speed \(w\) of the evolving surface \(\partial K_t\) as \(t\) decreases
satisfies
\begin{equation}\label{eq:flux}
 w = |\nabla u|^{-1}, \qquad
 \int_{\partial K_t} w^{-1}\, d\mathcal{H}^2 = 4\pi C(K).
\end{equation}

To record the asymptotic behavior of \(u\) at infinity, choose \(A > 0\)
such that \(K \subset A\mathbb{B}^3\). By comparison with \(A/|x|\), the Kelvin
transform \(U(y) = |y|^{-1} u(y/|y|^2)\) is harmonic and bounded by \(A\)
on the punctured ball \(0 < |y| < 1/A\), so its singularity at the origin
is removable. For any \(r > A\), pick \(t\) with
\(K_t \subset \operatorname{int}(r\mathbb{B}^3)\); flux conservation and the mean
value property for harmonic functions give
\[
 I = -r^2 \frac{d}{dr} \int_{\mathbb{S}^2} u(r\omega)\, d\mathcal{H}^2(\omega)
   = -4\pi r^2 \frac{d}{dr}\frac{U(0)}{r} = 4\pi U(0).
\]
Consequently \(U(0) = C(K)\), and expanding \(U\) about the origin gives,
uniformly in \(\omega \in \mathbb{S}^2\),
\[
 u(r\omega) = r^{-1} U(\omega/r) = \frac{C(K)}{r} + O(r^{-2})
 \qquad \text{as } r \to \infty.
\]

We next rewrite the weighted integral of the mean heights appearing in
Proposition~\ref{prop:weighted} in terms of \(W_L\). For any smooth
strictly convex body \(L\) and any \(b > R_L\), integrating by parts in
\eqref{eq:cuts} gives
\begin{equation}\label{eq:layer}
 \int_0^{R_L}
 \frac{r\bigl(\sigma(p_L(r)) - kr\bigr)}{b^2 - r^2}\, dr
 = \frac{1}{4\pi}\left(\frac{V(L)}{b^2}
   + \int_0^{R_L} \frac{2r W_L(r)}{(b^2 - r^2)^2}\, dr\right).
\end{equation}
Specializing to \(L = K_t\), let \(\rho\) be the cut-off radius on
\(\partial K_t\) defined just before \eqref{eq:tail}. On a compact
slab of levels in \((0,1)\), the flow of \(\nabla u/|\nabla u|^2\)
identifies nearby level surfaces smoothly. Thus \(K_s\to K_t\)
in Hausdorff distance as \(s\to t\). After translating an interior point
of \(K_t\) to the origin, \(h_{K_t}\) has positive minimum. Thus uniform
convergence of support functions traps \(K_s\) between dilates of
\(K_t\) with factors tending to one. Monotonicity and \eqref{eq:scaling}
give \(R_{K_s}\to R_{K_t}\).
Testing the same planes in \eqref{eq:W} yields, uniformly in \(r\ge0\),
\[
 0 \le W_{K_{t-\epsilon}}(r) - W_{K_t}(r)
 \le V(K_{t-\epsilon}) - V(K_t) \qquad (0 < \epsilon < t).
\]
In a neighborhood of any pair \((b,t)\) with \(b>R_{K_t}\),
the upper limit on the right of \eqref{eq:layer} may be replaced by
a fixed number strictly between the nearby radii and the nearby
values of \(b\), since \(W\) vanishes beyond its radius. The estimate
above then gives joint continuity of \eqref{eq:layer} and of its
\(b\)-derivative by dominated convergence. In particular, the integral
is independent of the maximizing family, and no joint selection of
the heights in \(r\) and \(t\) is required.

\begin{lemma}\label{lem:motion}
For every \(t \in (0,1)\) and every \(r \in [0, R_{K_t})\),
\begin{equation}\label{eq:motion}
 \liminf_{\epsilon \downarrow 0}
 \frac{W_{K_{t-\epsilon}}(r) - W_{K_t}(r)}{\epsilon}
 \ge \int_{\{x \in \partial K_t : \rho(x) > r\}} w\, d\mathcal{H}^2.
\end{equation}
At \(r = 0\) the limit exists and equality holds.
\end{lemma}

\begin{proof}
Fix \(0<\epsilon<t\). Testing \eqref{eq:W} for \(K_{t-\epsilon}\) with the
maximizing heights \(p_{K_t}(r)\) and applying the coarea formula, we
obtain
\[
 \begin{aligned}
 W_{K_{t-\epsilon}}(r) - W_{K_t}(r)
 &\ge V\bigl((K_{t-\epsilon} \setminus K_t) \cap \Pi(p_{K_t}(r))\bigr)\\
 &= \int_{t-\epsilon}^t \int_{\partial K_s \cap \Pi(p_{K_t}(r))}
      w\, d\mathcal{H}^2\, ds.
 \end{aligned}
\]
Pull back the surface integrals to \(\partial K_t\) by the flow above.
The Jacobians and \(w\) vary smoothly, and the cutting planes are fixed.
The indicator of the polyhedral region converges pointwise off
\(\partial K_t\cap\partial\Pi(p_{K_t}(r))\), a set of area zero.
Dominated convergence gives continuity at \(s=t\). Dividing by
\(\epsilon\), letting \(\epsilon\downarrow0\), and invoking
\eqref{eq:tail} yields \eqref{eq:motion}. At \(r = 0\) we have \(W_{K_t}(0) = V(K_t)\) and
\[
 -\frac{d}{dt}V(K_t) = \int_{\partial K_t} w\, d\mathcal{H}^2,
\]
giving equality.
\end{proof}

To motivate the lower bound in Lemma~\ref{lem:path}, consider only
the scalar integral on the right of \eqref{eq:weighted}. Setting
\(k=0\) gives \(M=1\). For \(\xi\ge0\), the calculation at the start
of Appendix~\ref{app:scalar} specializes to
\[
 \frac{d}{d\xi} \int_0^1 \frac{\xi^3 s\sqrt{1 - s^2}}{(1 + \xi^2 s^2)^{3/2}}\, ds
 = \frac{\xi^2}{1 + \xi^2} = \sin^2(\theta/2)
 \qquad \bigl(\xi = \tan(\theta/2)\bigr).
\]
In the disk model, \(1/b=\sin^2(\pi t/2)\) and
\(1/\sqrt{b-1}=\tan(\pi t/2)\). This explains the half-angle
parametrization. Integrating from \(\xi=0\) gives
\(\xi-\arctan\xi\), which also equals
\[
 \max_{0\le\theta\le\pi}
 \left\{\xi\sin^2(\theta/2)-\frac{\theta-\sin\theta}{2}\right\},
\]
since the derivative with respect to \(\theta\) is
\(\sin(\theta/2)(\xi\cos(\theta/2)-\sin(\theta/2))\), and the maximum
is attained at \(\theta=2\arctan\xi\). For \(k>0\) we subtract
\((k/4)\sin^4(\theta/2)\) from \(\sin^2(\theta/2)\).
Appendix~\ref{app:scalar} proves the resulting comparison for the
full range of \(k\).

\begin{lemma}\label{lem:path}
For \(0 \le \theta \le \pi\), define
\begin{equation}\label{eq:path}
 P(\theta) = \int_0^\theta
 \sin^2(t/2)\left(1 - \frac{k}{4}\sin^2(t/2)\right)\, dt.
\end{equation}
Then, for every \(\xi \ge 0\) and every \(\theta \in [0,\pi]\),
\begin{equation}\label{eq:scalar}
 \int_0^M \frac{\xi^3 s\bigl(\sqrt{1 - (2 - M^2)s^2}
          - ks\bigr)}{(1 + \xi^2 s^2)^{3/2}}\, ds
 \ge \xi P'(\theta) - P(\theta).
\end{equation}
\end{lemma}

The tangent line to \(P\) at \(\theta = \pi\) determines the endpoint
parameters of our minimization. Put
\begin{equation}\label{eq:normalized-endpoint}
 A_k = \pi P'(\pi) = \pi\left(1 - \frac{k}{4}\right),
\end{equation}
so that \(P(\pi) + P'(\pi)(\theta - \pi) - \theta^2/(2\pi)\) achieves
its maximum at \(\theta = A_k\). For \(t \in (0,1)\), define
\begin{equation}\label{eq:min}
 F(t) = \min_{b > R_{K_t}}\left\{b P(tA_k)
   + \int_0^{R_{K_t}} \frac{r\bigl(\sigma(p_{K_t}(r)) - kr\bigr)}{b^2 - r^2}\, dr\right\}.
\end{equation}
The objective function is strictly convex in \(b\) and admits a unique
minimizer \(b = b(t) > R_{K_t}\), characterized by the stationarity
equation
\[
 2b \int_0^{R_{K_t}} \frac{r\bigl(\sigma(p_{K_t}(r)) - kr\bigr)}{(b^2 - r^2)^2}\, dr
 = P(tA_k).
\]
Indeed, \(P(tA_k)>0\), and the left side is strictly decreasing in
\(b\) since the derivative of \(2b/(b^2-r^2)^2\) is
\(-2(3b^2+r^2)/(b^2-r^2)^3\). It tends to zero at infinity and to
\(+\infty\) as
\(b\downarrow R_{K_t}\). In fact, \eqref{eq:cuts} gives
\(\sigma(p_{K_t}(r))-kr\ge k(R_{K_t}-r)\). At \(b=R_{K_t}\) this
gives a logarithmically divergent lower bound, so the claim follows
by monotone convergence. Joint continuity from \eqref{eq:layer}
and strict monotonicity imply that both \(b(t)\) and \(F(t)\) are
continuous on \((0,1)\). Substituting the
stationarity equation into \eqref{eq:weighted} (with \(L = K_t\) and
\(b = b(t)\)), applying \eqref{eq:scalar} at \(\theta = tA_k\) so that
the terms involving \(P(tA_k)\) cancel, and dividing by \(\xi > 0\), we
obtain the area estimate
\begin{equation}\label{eq:areabound}
 \frac{1}{4\pi} \int_{\partial K_t} \frac{d\mathcal{H}^2}{\sqrt{b^2 - \rho^2}}
 \ge b P'(tA_k).
\end{equation}

For smooth domains, Agostiniani and Mazzieri~\mbox{\cite[Thm.~1.1(ii)]{AgM}}
prove monotonicity of rescaled integrals of suitable powers of the
field strength over level surfaces. The monotone quantity below
comes from minimizing \eqref{eq:min} separately at each level.

\begin{proposition}\label{prop:flux}
With \(F\) defined by \eqref{eq:min}, the function
\[
 t \longmapsto F(t) - \frac{t}{4} A_k^2 C(K)
\]
is nonincreasing on \((0,1)\).
\end{proposition}

\begin{proof}
Fix \(t \in (0,1)\) and let \(0 < \epsilon < t\). Since
\(R_{K_{t-\epsilon}} \ge R_{K_t}\), we may test the minimum defining
\(F(t)\) with \(b(t-\epsilon)\). Using \eqref{eq:layer} and discarding
the nonnegative contribution over \((R_{K_t}, R_{K_{t-\epsilon}}]\), we
find
\[
 \begin{aligned}
 &F(t-\epsilon) - F(t)
  - b(t-\epsilon)\bigl[P((t-\epsilon)A_k) - P(tA_k)\bigr]\\
 &\qquad \ge \frac{V(K_{t-\epsilon}) - V(K_t)}{4\pi b(t-\epsilon)^2}
   + \frac{1}{4\pi} \int_0^{R_{K_t}}
     \frac{2r\bigl(W_{K_{t-\epsilon}}(r) - W_{K_t}(r)\bigr)}
          {(b(t-\epsilon)^2 - r^2)^2}\, dr.
 \end{aligned}
\]
Divide both sides by \(\epsilon\) and take the lower limit as
\(\epsilon \downarrow 0\). The integrand is nonnegative, and the weights
converge uniformly on \([0, R_{K_t}]\) since
\(b(t-\epsilon) \to b(t) > R_{K_t}\). Apply Fatou's lemma along
any sequence \(\epsilon\downarrow0\) and use Lemma~\ref{lem:motion}
at each fixed \(r<R_{K_t}\). The endpoint is immaterial for \(dr\).
Since \(\rho\) is measurable, Fubini's theorem applies to the region
\(0<r<\rho(x)\). Including the volume derivative at \(r=0\), the
factor multiplying \(w(x)\) is therefore, even when \(\rho(x)=R_{K_t}\),
\[
 \frac{1}{b^2} + \int_0^{\rho(x)} \frac{2r}{(b^2 - r^2)^2}\, dr
 = \frac{1}{b^2 - \rho(x)^2}.
\]
For \(n=3\) and \(p=2\), the H\"older estimate preceding (2.7)
in~\cite{Xiao17} pairs \(w^{-1/2}\) with \(w^{1/2}\). Equality
requires constant field strength on the level surface. Here we pair
\(w^{-1/2}\) with \(w^{1/2}(b^2-\rho^2)^{-1/2}\), as suggested by
the disk calculation in Section~\ref{sec:ball}. Cauchy--Schwarz, \eqref{eq:flux}
and \eqref{eq:areabound} give
\begin{equation}\label{eq:square}
 \begin{aligned}[b]
 \limsup_{\epsilon \downarrow 0} \frac{F(t) - F(t-\epsilon)}{\epsilon}
 &\le A_k b P'(tA_k)
      - \frac{1}{4\pi} \int_{\partial K_t} \frac{w}{b^2 - \rho^2}\, d\mathcal{H}^2\\
 &\le A_k b P'(tA_k) - \frac{b^2 P'(tA_k)^2}{C(K)}\\
 &\le \frac{A_k^2 C(K)}{4}.
 \end{aligned}
\end{equation}
For any \(\delta > 0\), the continuous function
\(t \mapsto F(t) - \frac{t}{4}A_k^2 C(K) - \delta t\) must attain its
maximum on every compact subinterval of \((0,1)\) at the left endpoint;
otherwise, at a maximum lying away from the left endpoint its upper left
derivative would be nonnegative, contradicting \eqref{eq:square}. Letting
\(\delta \to 0\) completes the proof.
\end{proof}

\begin{proof}[Proof of Theorem~\ref{thm:main}]
\emph{Step 1: The endpoint estimate for a normalized polytope.}
Maintain the normalization \(S(K) = 2\pi\) and the notation of
\eqref{eq:normalized-endpoint}. For sufficiently small \(t > 0\), the
uniform asymptotic expansion of \(u\) at infinity implies
\(K_t \subset (2C(K)/t)\mathbb{B}^3\), so that \(R_{K_t} = O(t^{-1})\) by
\eqref{eq:scaling}. Testing \eqref{eq:min} with \(b = t^{-2}\) and using
\eqref{eq:cuts} yields
\[
 0 \le F(t) \le b P(tA_k) + \frac{V(K_t)}{4\pi(b^2 - R_{K_t}^2)} = O(t),
\]
since \(P(tA_k) = O(t^3)\) by \eqref{eq:path} and \(V(K_t) = O(t^{-3})\).
Thus \(F(0+) = 0\), and Proposition~\ref{prop:flux} gives
\(F(t) \le tA_k^2 C(K)/4\) for all \(t \in (0,1)\).

On the other hand, since \(K \subset K_t\), testing \eqref{eq:W} with
the supporting planes of \(K\) for \(0 \le r \le 1\) yields
\[
 W_{K_t}(r) \ge V(K)(1 - 3r^2 + 2r^3) = 6V(K) \int_r^1 \tau(1 - \tau)\, d\tau,
\]
and in particular \(R_{K_t} \ge 1\). Setting
\[
 J(b) = \int_0^1 \frac{r(1-r)}{b^2 - r^2}\, dr,
\]
we insert
\(V(K_t) \ge V(K)\), the preceding lower bound on \([0,1]\), and
\(W_{K_t} \ge 0\) on \((1, R_{K_t}]\) into \eqref{eq:layer}. An integration
by parts gives
\[
 \frac{V(K)}{4\pi}\left(\frac{1}{b^2}
 + \int_0^1 (1 - 3r^2 + 2r^3)\frac{2r}{(b^2 - r^2)^2}\, dr\right)
 = \frac{6V(K)}{4\pi} J(b) = k J(b).
\]
Consequently, evaluating at \(b = b(t) > 1\), we obtain
\begin{equation}\label{eq:integrated}
 \frac{t A_k^2 C(K)}{4} \ge F(t)
 \ge P(tA_k) + (b - 1)P(tA_k) + k J(b).
\end{equation}
For all \(t < 1\) sufficiently close to \(1\), Lemma~\ref{lem:endpoint}
in Appendix~\ref{app:scalar} bounds the sum of the last two terms in
\eqref{eq:integrated} from below by \(k(1 - \log 2) - k^2/12\),
uniformly in \(b > 1\). We may therefore let \(t \uparrow 1\) without
assuming that \(b(t)\) converges, and apply the first estimate of
Lemma~\ref{lem:endpoint} to obtain
\[
 \begin{aligned}
 \frac{A_k^2 C(K)}{4}
 &\ge P(A_k) + k(1 - \log 2) - \frac{k^2}{12}\\
 &\ge \frac{A_k^2}{2\pi}
    + k\left(1 - \log 2 - \frac{3\pi}{32}\right)
    + k^2\left(\frac{\pi}{32} - \frac{1}{12}\right).
 \end{aligned}
\]
Setting \(\beta = \pi/32 - 1/12 > 0\), dividing by \(A_k^2/4\), and
recalling that \(A_k^2 = \pi^2(1 - k/4)^2\), we arrive at
\begin{equation}\label{eq:normalized-gain}
 C(K) \ge \frac{2}{\pi}
 + \frac{k}{3(1 - k/4)^2}\left(\gamma + \frac{12\beta}{\pi^2}k\right).
\end{equation}

\emph{Step 2: Rescaling and approximation.}
Now let \(K\) be a solid polytope of arbitrary surface area, and put
\(\lambda = \sqrt{2\pi/S(K)}\). Then \(S(\lambda K) = 2\pi\), and
\[
 k(\lambda K) = \frac{3V(\lambda K)}{2\pi} = k(K), \qquad
 \frac{k(K)}{3\lambda} = \frac{V(K)}{S(K)}, \qquad
 \frac{2}{\pi\lambda} = \sqrt{\frac{2S(K)}{\pi^3}}.
\]
Applying \eqref{eq:normalized-gain} to \(\lambda K\), dividing by
\(\lambda\), and using the scaling \(C(\lambda K) = \lambda C(K)\), we
find
\begin{equation}\label{eq:solid-gain}
 C(K) \ge \sqrt{\frac{2S(K)}{\pi^3}}
 + \frac{V(K)}{S(K)}\,\frac{\gamma + 12\beta k(K)/\pi^2}{(1 - k(K)/4)^2}.
\end{equation}
For an arbitrary compact convex set \(K \subset \R^3\) with \(V(K) > 0\),
let \(Q_j\) be the convex hull of a finite \(1/j\)-net in \(K\)
containing four affinely independent points. Each \(Q_j\) is a solid
polytope satisfying \(Q_j \subset K \subset Q_j + j^{-1} \mathbb{B}^3\). By
monotonicity of capacity and continuity of volume and surface area under
Hausdorff convergence~\mbox{\cite[Lemma~3.3]{SvH}},
\[
 C(K) \ge \limsup_{j \to \infty} C(Q_j), \qquad
 \lim_{j \to \infty} S(Q_j) = S(K), \qquad
 \lim_{j \to \infty} V(Q_j) = V(K).
\]
Since \(k \le 1/\sqrt{2}\), the right-hand side of
\eqref{eq:solid-gain} depends continuously on volume and surface area, so
\eqref{eq:solid-gain} remains valid for \(K\) itself. Moreover, when
\(V(K) > 0\), its right-hand side exceeds that of \eqref{eq:main} by the
strictly positive quantity
\[
 \frac{12\beta}{\pi^2}\,\frac{V(K)}{S(K)}\,\frac{k(K)}{(1 - k(K)/4)^2} > 0.
\]
Hence \eqref{eq:main} is strict for every convex body, and since
\(\gamma > 0\) and \((1 - k(K)/4)^{-2} > 1\), the other two
inequalities in Theorem~\ref{thm:main} are strict as well.

\emph{Step 3: The planar bound.}
It remains to treat the degenerate case \(V(K) = 0\). After a rigid
motion, we may assume that \(K \subset \{x_3 = 0\}\); write
\(\mathcal{H}^2(K) = \pi a^2 > 0\) and \(D_a = a\mathbb{B}^3 \cap \{x_3 = 0\}\). For \(f \in \operatorname{Lip}_c(\R^3)\), set
\[
 E(f) = \|\nabla f\|_2^2, \qquad
 m(f) = \mathcal{H}^2\{x : x_3 = 0,\ f(x) \ge 1\}.
\]
Note that
\[
 4\pi C(K) = \inf\{E(f) : f \in \operatorname{Lip}_c(\R^3),\ 0 \le f \le 1,\ f|_K = 1\}:
\]
truncating a smooth competitor to \([0,1]\) does not increase its energy,
while conversely mollifications \(f_\epsilon\) of an admissible Lipschitz
function converge uniformly and in \(H^1\), so that
\(f_\epsilon / \min_K f_\epsilon\) are smooth competitors with energies
tending to \(E(f)\).

We use two-point polarization~\mbox{\cite[Def.~5.1 and Lemmas~5.1, 5.3]{BrockSolynin}}.
For a closed vertical half-space \(H\), let \(T\) denote reflection in
\(\partial H\). Defining the polarization of \(f\) with respect to \(H\) by
\[
 f^H =
 \begin{cases}
  \max\{f, f \circ T\} & \text{in } H,\\
  \min\{f, f \circ T\} & \text{outside } H,
 \end{cases}
\]
pairing \(x\) with \(Tx\) yields the identities \(m(f^H) = m(f)\) and
\(E(f^H) = E(f)\), together with the Lipschitz bound
\(\operatorname{Lip}(f^H) \le \operatorname{Lip}(f)\).
On the set where \(f=f\circ T\) their gradients agree almost
everywhere, so ties do not affect the energy identity.

Now let \(f \in \operatorname{Lip}_c(\R^3)\) satisfy
\(m(f) \ge \pi a^2\) and \(\operatorname{supp} f \subset R\mathbb{B}^3\).
Replacing \(f\) by \(\min\{1, f_+\}\), we may assume \(0 \le f \le 1\).
Let \(q\) be a minimizer of
\[
 \min\left\{\int_{\R^3} |x|^2 \eta\, dx :
 \begin{array}{l}
  0 \le \eta \le 1, \quad \operatorname{supp} \eta \subset R\mathbb{B}^3, \quad m(\eta) \ge \pi a^2,\\
  \operatorname{Lip}(\eta) \le \operatorname{Lip}(f), \quad E(\eta) \le E(f)
 \end{array}\right\},
\]
where the admissible class contains the truncated \(f\).
On the fixed ball the Arzel\`a--Ascoli theorem gives uniform
precompactness. Under uniform convergence the upper limit of the
indicators of \(\{\eta\ge1\}\) is bounded by the indicator for the
limit, so \(m\) is upper semicontinuous. The uniform Lipschitz bound
and fixed support give a weakly convergent \(H^1\) subsequence with
the same limit. Lower semicontinuity of \(E\) and continuity of the
moment under uniform convergence prove existence.
For a closed vertical half-space \(H\) with \(0\in\operatorname{int}H\),
we have \(|x|<|Tx|\) on \(\operatorname{int}H\). Thus moving the
larger value toward the origin preserves the support constraint,
and \(q^H\) is admissible. Minimality gives
\[
 0 \ge \int_{\R^3} |x|^2 (q - q^H)\, dx
   = \int_H (|Tx|^2 - |x|^2)\bigl(q(Tx) - q(x)\bigr)_+\, dx \ge 0.
\]
It follows that \(q(x) \ge q(Tx)\) on \(H\). For any two points
\(x, y \in \{x_3 = 0\}\) with \(|x| < |y|\), applying this to the
half-space \(H = \{z \in \R^3 : |z - x| \le |z - y|\}\) shows that
\(q(x) \ge q(y)\). By continuity and the constraint \(m(q) \ge \pi a^2\),
we conclude that \(q|_{D_a} = 1\), and consequently
\[
 4\pi C(D_a) \le E(q) \le E(f) \qquad \text{whenever } m(f) \ge \pi a^2.
\]
Taking the infimum over admissible \(f\) gives \(C(K)\ge C(D_a)\).
We verify the disk value~\mbox{\cite[p.~773]{CFG}} in our normalization.
Off \(D_1\), the unique root \(b>1\) of the confocal equation in
Section~\ref{sec:ball} is
\[
 b=\frac{1+|x|^2+\sqrt{(|x|^2-1)^2+4x_3^2}}{2}.
\]
Thus \(b\) extends continuously by \(1\) on the disk, including the
rim, and \(b-1\le |x|^2\le b\). Twice differentiating the confocal
equation and using the formula for \(|\nabla b|\) gives
\[
 \Delta b=\left(\frac{1}{b}+\frac{1}{2(b-1)}\right)|\nabla b|^2,
 \qquad
 \frac{d^2t}{db^2}=-\left(\frac{1}{b}+\frac{1}{2(b-1)}\right)\frac{dt}{db}.
\]
Thus \(u=t(b)\) is harmonic off \(D_1\), extends continuously by one
on \(D_1\), and has regular intermediate levels. The flux and Kelvin
transform arguments leading to \eqref{eq:flux} and the expansion at
infinity apply verbatim, since they use no smoothness of the conductor.
As \(t=(2/\pi)\arctan(1/\sqrt{b-1})\), we obtain
\(C(D_1)=\lim_{|x|\to\infty}|x|u(x)=2/\pi\).
Scaling gives \(C(D_a)=2a/\pi\). Since
\(S(K)=2\pi a^2\) and \(V(K)=k(K)=0\), this establishes all three
inequalities for planar sets, and shows that equality in any one of them
is equivalent to \(C(K) = C(D_a)\).

\emph{Step 4: Rigidity for planar plates.}
For a related equality argument for condenser capacity under
polarization, see Betsakos and
Pouliasis~\mbox{\cite[Thm.~2.8 and Cor.~2.9]{BetsakosPouliasis}}.
For plates we derive the reflection alternative directly by taking
traces on \(\{x_3=0\}\).
Suppose now that \(C(K) = C(D_a)\). Choose a minimizing sequence
\(f_j \in \operatorname{Lip}_c(\R^3)\) with \(0 \le f_j \le 1\),
\(f_j|_K = 1\), and \(E(f_j) \to 4\pi C(K)\). Since \((f_j + f_\ell)/2\)
is admissible, the parallelogram identity gives
\[
 E(f_j - f_\ell) \le 2E(f_j) + 2E(f_\ell) - 16\pi C(K) \to 0.
\]
By the Sobolev and trace inequalities, \((f_j)\) converges in
\(L^6(\R^3) \cap H^1_{\mathrm{loc}}(\R^3)\) to a limit \(f\) satisfying
\(\operatorname{Tr} f = 1\) a.e.\ on \(K\).

Let \(H\) be any closed vertical half-space. For either pair
\((\eta_j, \Omega) = (f_j, \R^3 \setminus K)\) or
\((\eta_j, \Omega) = (f_j^H, \{x_3 > 0\})\), and for any test function
\(\varphi \in C_c^\infty(\Omega)\) and \(\lambda \in \R\), we have
\(m(\eta_j + \lambda\varphi) \ge \pi a^2\): the first perturbation leaves
the values on \(K\) unchanged, while the second leaves all values on
\(\{x_3 = 0\}\) unchanged. The planar bound established above therefore
gives \(E(\eta_j + \lambda\varphi) \ge 4\pi C(D_a) = 4\pi C(K)\). Minimizing
this quadratic polynomial in \(\lambda\) and recalling that
\(E(\eta_j) = E(f_j)\), we find
\[
 \left|\int_{\R^3} \eta_j \Delta\varphi\, dx\right|^2
 \le \bigl(E(f_j) - 4\pi C(K)\bigr) E(\varphi).
\]
Observe that for \(b_1 \ge b_2\), the function
\(s \mapsto |s - b_2|^6 - |s - b_1|^6\) is nondecreasing, so that
\[
 |a_1 - b_1|^6 + |a_2 - b_2|^6 \le |a_1 - b_2|^6 + |a_2 - b_1|^6
 \qquad \text{whenever } a_1 \ge a_2.
\]
Sorting the values of \(f_j\) and \(f\) on each pair \(\{x, Tx\}\) and
integrating over \(H\) therefore gives
\[
 \|f_j^H - f^H\|_6 \le \|f_j - f\|_6 \to 0.
\]
Passing to the limit in the variational estimate gives
\(\Delta f=0\) on \(\R^3\setminus K\) and \(\Delta f^H=0\) on
\(\{x_3>0\}\) in the sense of distributions. We use their smooth
representatives given by Weyl's lemma. On the upper half-space the
polarization formula holds pointwise, since both sides are continuous
there and agree almost everywhere.

Because \(0 \le f \le 1\) a.e., \(f \in L^6(\R^3)\), and
\(\R^3 \setminus K\) is connected, the strong maximum principle implies
\(f < 1\) on \(\R^3 \setminus K\). There the trace on \(\{x_3 = 0\}\)
coincides with the restriction of the smooth harmonic representative of
\(f\). Combined with \(\operatorname{Tr} f = 1\) a.e.\ on \(K\), this
identifies \(\{\operatorname{Tr} f = 1\}\) with \(K\) up to a planar
null set.

On the connected open set \((\operatorname{int} H) \cap \{x_3 > 0\}\), the nonnegative
harmonic functions \(f^H - f\) and \(f^H - f \circ T\) have identically
vanishing product. By the strong maximum principle, one of them vanishes
identically, so that either \(f \ge f \circ T\) or \(f \le f \circ T\)
throughout \((\operatorname{int} H)\cap\{x_3>0\}\).
For this fixed reflection, local \(H^1\) regularity gives convergence
in \(L^2\) on compact planar patches to the traces as \(x_3\downarrow0\).
The order passes to the traces since the positive cone is closed in
\(L^2\). As \(T\) preserves the parallel planes,
\(\operatorname{Tr}(f\circ T)=(\operatorname{Tr}f)\circ T\).
Comparing the sets where these traces equal \(1\) gives, up to
planar null sets,
\[
 K \cap H \subseteq T(K) \cap H
 \qquad \text{or} \qquad
 T(K) \cap H \subseteq K \cap H.
\]
If \(\partial H\) bisects the area of \(K\), so that
\(\mathcal{H}^2(K \cap H) = \pi a^2/2\), then the two sets have equal positive
area and therefore agree almost everywhere. Since both are closed convex
sets in \(\{x_3 = 0\}\) equal to the closures of their planar interiors,
no interior point of either set can lie outside the other; thus they
coincide, and reflecting gives \(T(K) = K\). Every area-bisecting line
in the plane is therefore an axis of symmetry of \(K\) and must pass
through the planar centroid \(x_0\) of \(K\).

Finally, for each unit vector \(e\) in the plane \(\{x_3 = 0\}\), the
function \(s \mapsto \mathcal{H}^2(K \cap \{x : x \cdot e \le s\})\) is
continuous (every line has planar measure zero) and ranges from \(0\) to
\(\pi a^2\), so some line perpendicular to \(e\) bisects the area of
\(K\). That line passes through \(x_0\) and is an axis of symmetry; hence
every line through \(x_0\) is an axis of symmetry of \(K\). Composing pairs
of such reflections yields every rotation about \(x_0\). By compactness and
convexity, \(K\) must be the closed disk centered at \(x_0\) of radius
\(\max_{x \in K} |x - x_0|\), which equals \(a\) by the area constraint.
Conversely, \(C(D_a) = 2a/\pi\) and rigid-motion invariance give
equality in all three inequalities of Theorem~\ref{thm:main} for every
planar circular disk.
\end{proof}

\appendix
\section{The supporting inequality at the last cut}\label{app:secant}

We prove Lemma~\ref{lem:support} by varying the surface area measure.
Under Blaschke interpolation the Kneser--S\"uss inequality gives
concavity of the two-thirds power of volume in dimension three
(see~\mbox{\cite[\S18.2, (77)]{Gardner}}).
The square of Newtonian capacity fails to be concave
under Blaschke interpolation~\mbox{\cite[(2.3), Prop.~2.5]{BFL}}.
We need a lower supporting line for volume itself at a specified
point. Lemma~\ref{lem:pair} bounds the volume increment between
parameters where the derivatives agree. We use this bound to show
that the sublevel sets of the derivative are intervals. Together with
\(\Delta(Q)>0\) for the approximating polytopes, this gives the
required supporting line.

Our argument uses inner parallel polytopes. For the limitations of
volume bounds based on the alternating Steiner polynomial,
see~\mbox{\cite[Remark~4.1]{HS}}. The order imposed below on the surface
area measures will allow us to compare the mixed area measures
directly, using \eqref{eq:face} and \eqref{eq:difference}.

\begin{lemma}[Inner parallel polytopes]\label{lem:pair}
Let \(P\) and \(Q\) be solid polytopes such that
\(\mu = S(Q, \cdot) - S(P, \cdot) \ge 0\), \(\mu \ne 0\), and
\(\int (h_Q - h_P)\, d\mu = 0\). Then
\[
 4\bigl(V(Q) - V(P)\bigr) \le \int (h_Q + h_P)\, d\mu.
\]
\end{lemma}

\begin{proof}
Translate \(P\) so that \(0 \in \operatorname{int} P\), and define the
inner parallel bodies and the inradius by
\[
 H_s = \{x \in \R^3 : x + sP \subset Q\} \quad (s \ge 0), \qquad
 r = \max\{s \ge 0 : H_s \ne \varnothing\}.
\]
Compactness and nonempty interiors ensure that \(0 < r < \infty\). Since
\(\mu\) is balanced, all integrals in the statement are translation
invariant; translating \(Q\) if necessary, we may assume that
\(rP \subset Q\). Then
\[
 0 = \int (h_Q - h_P)\, d\mu \ge (r - 1) \int h_P\, d\mu,
 \qquad \int h_P\, d\mu > 0,
\]
whence \(r \le 1\) and \(H_s \supset (r - s)P\) for all \(0 \le s < r\).

For each \(x \in Q\), the largest \(s\) such that \(x \in H_s\) is given
by
\[
 \min_{v \in \operatorname{supp} S(Q, \cdot)} \frac{h_Q(v) - x \cdot v}{h_P(v)}.
\]
The minimizing normal is unique outside a finite union of planes. On the
region where a given normal \(v\) achieves the minimum, the level slice
at \(s\) is \(H_s \cap \{x : x \cdot v = h_Q(v) - s h_P(v)\}\), with
\(|d(x \cdot v)|=h_P(v)\,ds\). For \(s<r\), every facet of \(H_s\)
comes from one of these inequalities, since its half-space description
is obtained by subtracting \(s h_P(v)\) from each height of \(Q\).
Redundant inequalities contribute zero area. Slicing on each region
and summing gives the volume formula (cf.~\mbox{\cite[Prop.~2.6]{RS}})
\[
 V(Q) = \int_0^r \int h_P\, dS(H_s, v)\, ds.
\]
Since the integration runs over \(0 \le s < r\), where \(H_s\) has
nonempty interior, no area measure is required for the possibly
degenerate set \(H_r\).

At every atom \(v\) of \(S(P, \cdot)\), inequality \eqref{eq:face} implies
\[
 S(Q, P, \{v\}) \ge \sqrt{S(Q, \{v\}) S(P, \{v\})} \ge S(P, \{v\}).
\]
Because \(S(P,\cdot)\) is concentrated on those finitely many atoms,
\(S(Q,P,\cdot)\ge S(P,\cdot)\). For \(0<s<r\le1\) it follows that
\(S(Q,P,\cdot)-sS(P,\cdot)\ge0\). Also \(H_s+sP\subset Q\), so
\(h_Q-h_{H_s}-s h_P\ge0\). Expanding by \eqref{eq:difference} and
symmetry of mixed volumes now gives
\[
 \begin{aligned}
 &\int h_P\,\bigl(dS(Q, v) - dS(H_s, v)\bigr)
   - 2s \int h_Q\, dS(P, v) + 3s^2 V(P)\\
 &\qquad = \int (h_Q - h_{H_s} - s h_P)\,
           \bigl(dS(Q, P, v) - s\, dS(P, v) + dS(H_s, P, v)\bigr) \ge 0.
 \end{aligned}
\]
Integrating from \(s = 0\) to \(s = r\) yields
\[
 V(Q) \le r \int h_P\, dS(Q, v) - r^2 \int h_Q\, dS(P, v) + r^3 V(P).
\]
Expanding \(\mu = S(Q, \cdot) - S(P, \cdot)\) and using
\(h_Q \ge r h_P\), we conclude that
\[
 \begin{aligned}[b]
 &\int (h_Q + h_P)\, d\mu - 4\bigl(V(Q) - V(P)\bigr)\\
 &\quad = \int h_P\, dS(Q, v) - \int h_Q\, dS(P, v) + V(P) - V(Q)\\
 &\quad \ge (1 - r) \int (h_Q - r h_P)\,\bigl(dS(Q, P, v) - dS(P, v)\bigr)
            + (1 - r)^3 V(P) \ge 0.
 \end{aligned}\qedhere
\]
\end{proof}

\begin{proof}[Proof of Lemma~\ref{lem:support}]
Consider first a polytope \(Q\) satisfying \(V(Q) > V(K)\),
\(\Delta(Q) > 0\), and \(\mu = S(Q, \cdot) - S(K, \cdot) \ge 0\). Necessarily
\(\mu \ne 0\), since otherwise Minkowski's uniqueness
theorem~\mbox{\cite[Thm.~9]{Klain}} would force
\(Q\) to be a translate of \(K\), contradicting \(V(Q) > V(K)\). For every
\(t \ge 0\), the measure \(S(K, \cdot) + t\mu\) is finitely supported,
balanced, and satisfies
\(\operatorname{supp}(S(K, \cdot) + t\mu) \supset \{v_1, \ldots, v_N\}\).
Since the normals \(v_i\) positively span \(\R^3\), no great circle
carries the entire measure. By Minkowski's existence theorem for
polytopes~\cite{Minkowski} (see also~\mbox{\cite[Thm.~4]{Klain}}), there
exists a polytope \(P_t\) with \(S(P_t,\cdot)=S(K,\cdot)+t\mu\).
We fix its translation by placing its centroid at the origin.

Set \(\Phi(t) = V(P_t)\), so that \(\Phi(0) = V(K)\) and
\(\Phi(1) = V(Q)\). Because \(h_{P_t} \ge 0\), inequality \eqref{eq:mink}
and the isoperimetric inequality give
\[
 \begin{aligned}
 3V(K)^{2/3} \Phi(t)^{1/3} &\le \int h_{P_t}\, dS(K, v) \le 3\Phi(t),\\
 V(K) \le \Phi(t) &\le \frac{(S(K) + t\mu(\mathbb{S}^2))^{3/2}}{6\sqrt{\pi}}.
 \end{aligned}
\]
The bounds \(\mathcal{H}^2(F_i)h_{P_t}(v_i)\le3\Phi(t)\) keep
\(P_t\) locally bounded, since the \(v_i\) positively span \(\R^3\).
Along any sequence of parameters converging to \(t\), Blaschke's
selection theorem gives a convergent subsequence. Its limit has
volume at least \(V(K)>0\), hence still has centroid zero by
continuity of the first moments. Weak continuity of area
measures~\mbox{\cite[Lemma~3.3]{SvH}} and Minkowski's
uniqueness theorem~\mbox{\cite[Thm.~14.3.1]{SW}} identify the limit
with \(P_t\). Indeed, equal area measures imply equal volumes by
\eqref{eq:mink} in both orders, and the equality case then gives
translation equivalence. The centroids fix the translation. This
proves continuity, including at \(t=0\).

The first variation below is the three-dimensional case of
Kutateladze's formula for feasible directions~\cite[\S\S1.5--1.9, (1)]{Kutateladze}.
Indeed, \(S(K,\cdot)+(t+h)\mu\) is an area measure for every \(h\ge0\),
even when \(\mu\) itself is supported on a great circle.
We give a direct derivation to specify the normalization.
Applying \eqref{eq:mink} gives, for all \(s,t\ge0\),
\[
 \Phi(s)^{2/3} \le \Phi(t)^{2/3}
 + \frac{s - t}{3\Phi(t)^{1/3}} \int h_{P_t}\, d\mu.
\]
Interchanging \(s\) and \(t\) and letting \(s \to t\), we obtain
\[
 \Phi'(t) = \frac{1}{2} \int h_{P_t}\, d\mu \qquad (t \ge 0),
\]
understood as a right derivative at \(t = 0\). By continuity of \(P_t\),
the derivative \(\Phi'\) is continuous on \([0,\infty)\).

We claim that every sublevel set of \(\Phi'\) is an interval. If not,
continuity would produce a gap with endpoints \(0 \le a < b\) such that
\(\Phi'(a) = \Phi'(b)\) and \(\Phi'(t) > \Phi'(a)\) for all
\(t \in (a,b)\). Since \(S(P_b, \cdot) - S(P_a, \cdot) = (b - a)\mu\) and
\(\int (h_{P_b} - h_{P_a})\, d\mu = 0\), Lemma~\ref{lem:pair} yields
\[
 \int_a^b \Phi'(t)\, dt = \Phi(b) - \Phi(a) \le (b - a)\Phi'(a),
\]
a contradiction. Now set \(m=\Phi'(1)\). As \(P_1\) is a translate
of \(Q\) and \(\mu\) is balanced,
\(m-(\Phi(1)-\Phi(0))=\Delta(Q)/2>0\). Explicitly,
\[
 m = \frac{1}{2}\left(3V(Q) - \int h_Q\, dS(K, v)\right) > \Phi(1) - \Phi(0).
\]
By the mean value theorem, there exists \(s \in (0,1)\) with
\(\Phi'(s) < m\). If we also had \(\Phi'(t) < m\) for some \(t > 1\),
then setting \(c = \max\{\Phi'(s), \Phi'(t)\} < m\), the sublevel set
\(\{\Phi' \le c\}\) would contain both \(s\) and \(t\) while omitting
\(1\), contradicting the interval property. Hence \(\Phi'(t) \ge m\) for
all \(t>1\). On \([0,1]\), the sublevel set \(\{\Phi'\le m\}\)
is a closed interval ending at \(1\). Thus \(\Phi(t)-mt\) is
nondecreasing up to the left endpoint of that interval and
nonincreasing thereafter. Its minimum is attained at \(1\) since
\(\Phi(1)-m<\Phi(0)\). Combining the two regions yields
\[
 \Phi(t) \ge \Phi(1) + (t - 1)m \qquad (t \ge 0).
\]

To pass from polytopes to the general convex body \(D\) of
Lemma~\ref{lem:support}, choose an increasing sequence of finite sets
\(\mathcal{N}_j \subset \mathbb{S}^2\) containing \(\{v_1, \ldots, v_N\}\) whose
union is dense in \(\mathbb{S}^2\), and define
\[
 Q_j = \bigcap_{v \in \mathcal{N}_j} \{x \in \R^3 : x \cdot v \le h_D(v)\}.
\]
All \(Q_j\) are bounded by positive spanning of the \(v_i\) and
contain \(D\). Density and continuity of \(h_D\) give
\(Q_j\downarrow D\), hence convergence in Hausdorff distance.
The area measure comparison uses the prescribed normals. For each
\(v_i\), the height of \(Q_j\) agrees with that of \(D\), so its
face contains the corresponding face of \(D\). Since
\(S(D,\cdot)\ge S(K,\cdot)\) and \(S(K,\cdot)\) is concentrated on
these directions, we get
\[
 S(Q_j, \cdot) \ge S(K, \cdot) \qquad \text{and} \qquad
 \int h_{Q_j}\, dS(K, v) = \int h_D\, dS(K, v) = V(D) + 2V(K).
\]
For \(a>1\), \(S(aQ_j,\cdot)=a^2 S(Q_j,\cdot)\ge S(K,\cdot)\).
Expanding \(\Delta(aQ_j)\) and dropping the nonnegative term
\(a(V(Q_j)-V(D))\) gives
\[
 \Delta(aQ_j) \ge (a - 1)\bigl[a(a + 1)V(Q_j) - 2V(K)\bigr] > 0.
\]
We may therefore apply the polytope estimate proved above to
\(Q = (1 + 1/j)Q_j\) at \(t = \bigl(V(G) - V(K)\bigr)/\bigl(V(D) - V(K)\bigr)\). Writing
\(m\), \(\Phi\), and \(P_t\) for the associated quantities (which
depend on \(j\)), we have
\[
 \lim_{j \to \infty} m
 = \frac{1}{2}\left(3V(D) - \int h_D\, dS(K, v)\right) = V(D) - V(K)
\]
and therefore
\[
 \liminf_{j \to \infty} \Phi(t) \ge V(D) + (t - 1)\bigl(V(D) - V(K)\bigr) = V(G).
\]
Here \(t>0\) is fixed. The measures of \(P_t\) converge weakly to
\(S(K,\cdot)+t\tau\) by their defining formula and
\((1+1/j)Q_j\to D\). Applying \eqref{eq:mink} before passing to
the limit gives
\[
 \int h_G\,\bigl(dS(K, v) + t\, d\tau(v)\bigr)
 = \lim_{j \to \infty} \int h_G\, dS(P_t, v)
 \ge 3V(G)^{1/3} \liminf_{j \to \infty} \Phi(t)^{2/3} \ge 3V(G).
\]
Subtracting \(\int h_G\, dS(K, v) = V(G) + 2V(K) - \Delta(G)\) gives
\[
 t \int h_G\, d\tau \ge 2\bigl(V(G) - V(K)\bigr) + \Delta(G).
\]
Dividing by \(t>0\), using \(\Delta(G)>0\) and the choice of \(t\),
and noting that
\[
 \int h_D\, d\tau = 3V(D) - \int h_D\, dS(K, v) = 2\bigl(V(D) - V(K)\bigr)
\]
establishes \eqref{eq:secant}.
\end{proof}

\section{Comparison in the unit ball}\label{app:ball}

In the next lemma and its proof \(F_i,v_i\) refer to \(Q\) only.
We then return to the facets and normals of \(K\).

\begin{lemma}[Equal-area projection]\label{lem:projection}
Let \(Q\) be a full-dimensional intersection of \(\mathbb{B}^3\) with finitely
many closed half-spaces, and let \(F_i\) be its distinct planar faces of
positive area, with outer unit normals \(v_i\) and heights
\(\beta_i \in (-1,1)\). Then
\begin{equation}\label{eq:projection}
 \mathcal{H}^2(Q \cap \mathbb{S}^2) + \sum_i \frac{2\mathcal{H}^2(F_i)}{1 + \beta_i} \le 4\pi.
\end{equation}
\end{lemma}

\begin{proof}
Fix \(\omega \in \mathbb{S}^2\), and for each \(r \in (0,1)\) let \(x_r\) be the
metric projection of \(r\omega\) onto \(Q\). We first observe that there
is at most one \(r \in (0,1)\) with \(|x_r| < 1\) satisfying
\[
 r + \operatorname{dist}(r\omega, Q)
 = 1 + \sqrt{\frac{1 - r}{1 + r}}\,\sqrt{1 - |x_r|^2}.
\]
Indeed, the left-hand side is nondecreasing in \(r\) because the distance
function is \(1\)-Lipschitz. On the other hand, for \(r_1 < r_2\), the
minimality of the projections \(x_{r_1}\) and \(x_{r_2}\) implies
\[
 2r_1\,\omega \cdot (x_{r_2} - x_{r_1})
 \le |x_{r_2}|^2 - |x_{r_1}|^2
 \le 2r_2\,\omega \cdot (x_{r_2} - x_{r_1}),
\]
which forces \(|x_r|\) to be nondecreasing in \(r\); hence the right-hand
side decreases strictly between any two candidate solutions.

Now, for each face \(F_i\), parameters \(\beta_i < t < 1\), and unit
vectors \(e \perp v_i\), consider the pairing
\[
 \omega = t v_i + \sqrt{1 - t^2}\, e, \qquad
 x = \beta_i v_i + \sqrt{(1 + \beta_i)(1 - t)}\, e.
\]
For a fixed face this is Lambert's azimuthal equal-area projection
centered at \(v_i\), followed by a scaling and a translation.
Indeed, the Lambert radius on the unit sphere is
\(\sqrt{2(1-t)}\)~\mbox{\cite[\S24, (24--1)]{Snyder}}, and the scale
factor here is \(\sqrt{(1+\beta_i)/2}\). We show that the spherical
preimages of the relative interiors of distinct faces are disjoint
after omitting the centers \(\beta_i v_i\).
As \(t\) and \(e\) vary, \(x\) sweeps out the open disk in the plane of
\(F_i\) minus its center. In polar coordinates,
\[
 |x - \beta_i v_i|^2 = (1 + \beta_i)(1 - t)
 \qquad \text{and} \qquad
 d\mathcal{H}^2(\omega) = \frac{2\, d\mathcal{H}^2(x)}{1 + \beta_i}.
\]
Every point in the relative interior of \(F_i\) has norm less
than one by strict convexity of the ball. For such an \(x\) with
\(x\ne\beta_i v_i\), the pair \((t,e)\) above is unique. Since
\(-1<\beta_i<t<1\), we can choose \(r\in(0,1)\) with
\(r^2(1+t)=1+\beta_i\). Then
\[
 r\omega - x = (rt - \beta_i)v_i,
 \qquad \text{with} \qquad
 rt - \beta_i = (1 - r)\bigl(1 + r(1 + t)\bigr) > 0,
\]
so \((r\omega-x)\cdot(y-x)\le0\) for every \(y\in Q\).
Hence \(x=x_r\), even if the origin is outside \(Q\). Moreover,
since \(1-|x|^2=(1+\beta_i)(t-\beta_i)\), we have
\[
 r + \operatorname{dist}(r\omega, Q) - 1
 = r(1 - r)(1 + t)
 = \sqrt{\frac{1 - r}{1 + r}}\,\sqrt{1 - |x|^2}.
\]
Thus a common preimage would give the same \(r\) and the same
projection \(x_r\) in the relative interiors of two distinct faces,
which is impossible. Since \(\omega\cdot v_i=t>\beta_i\), these
preimages are also disjoint from
\(Q \cap \mathbb{S}^2\). The omitted centers and relative boundaries
have zero planar area. Integrating the area element over all faces yields
\eqref{eq:projection}.
\end{proof}

\begin{proof}[Proof of Lemma~\ref{lem:ball}]
For \(0 < s < R_{\mathbb{B}^3}\), the divergence theorem applied to \(Y_s\) gives
\[
 3V(Y_s) = \mathcal{H}^2(Y_s \cap \mathbb{S}^2) + 2\pi s^2 \sigma(p_{\mathbb{B}^3}(s)).
\]
Each cutting plane bounds a face of \(Y_s\) of area
\(s^2\mathcal H^2(F_i)>0\), so its height lies strictly between
\(-1\) and \(1\). Apply Lemma~\ref{lem:projection} to \(Y_s\) and
then Jensen's inequality to \(x\mapsto(1+x)^{-1}\) with the weights
\(\mathcal H^2(F_i)/(2\pi)\). This gives
\[
 \frac{\mathcal{H}^2(Y_s \cap \mathbb{S}^2)}{4\pi}
 \le 1 - \frac{s^2}{2\pi} \sum_{i=1}^N \frac{\mathcal{H}^2(F_i)}{1 + (p_{\mathbb{B}^3}(s))_i}
 \le 1 - \frac{s^2}{1 + \sigma(p_{\mathbb{B}^3}(s))}.
\]
Substituting this bound into the definition \eqref{eq:W} yields
\begin{equation}\label{eq:ode}
 \begin{aligned}
 \frac{3W_{\mathbb{B}^3}(s)}{4\pi}
 &= \frac{\mathcal{H}^2(Y_s \cap \mathbb{S}^2)}{4\pi}
    - s^2\bigl(\sigma(p_{\mathbb{B}^3}(s)) - ks\bigr)\\
 &\le 1 - s^2\left(\sigma(p_{\mathbb{B}^3}(s)) - ks
      + \frac{1}{1 + \sigma(p_{\mathbb{B}^3}(s))}\right).
 \end{aligned}
\end{equation}
Since \(x \mapsto x + (1 + x)^{-1}\) is increasing on \([0,\infty)\),
the lower bound \eqref{eq:cuts} implies
\[
 0 < \frac{3W_{\mathbb{B}^3}(s)}{4\pi} \le 1 - \frac{s^2}{1 + ks},
\]
from which it follows immediately that \(R_{\mathbb{B}^3} \le M\).

Using the defining relation
\(\sqrt{1 - (2 - M^2)M^2} = M^2 - 1 = kM\), one computes
directly that
\[
 \begin{aligned}
 &3 \int_s^M \tau\left(\sqrt{1 - (2 - M^2)\tau^2} - k\tau\right)\, d\tau\\
 &\qquad = 1 - s^2\left(\sqrt{1 - (2 - M^2)s^2} - ks
           + \frac{1}{1 + \sqrt{1 - (2 - M^2)s^2}}\right).
 \end{aligned}
\]
Indeed, the right side vanishes at \(M\) and has derivative
\(-3s(\sqrt{1-(2-M^2)s^2}-ks)\). This verification covers
\(M=\sqrt2\) without division by \(2-M^2\).
Setting \(s=0\) yields equality in \eqref{eq:ball} at zero. Moreover,
the integrand is nonnegative on \([0,M]\) because
\[
 1 - (2 - M^2)s^2 - (ks)^2 = 1 - \frac{s^2}{M^2} \ge 0.
\]
On the open set where \eqref{eq:ball} fails, necessarily
\(0<s<R_{\mathbb{B}^3}\). Comparing \eqref{eq:ode} with the explicit
integral forces
\(\sigma(p_{\mathbb{B}^3}(s))<\sqrt{1-(2-M^2)s^2}\).
Differentiating \eqref{eq:cuts} almost everywhere on this set gives
\[
 W_{\mathbb{B}^3}'(s) > -4\pi s\left(\sqrt{1 - (2 - M^2)s^2} - ks\right)
 \qquad \text{a.e.}
\]
If the excess of \(W_{\mathbb{B}^3}\) over the right-hand side of
\eqref{eq:ball} were positive somewhere, take the connected component
of its positivity set containing that point. By absolute continuity
the excess would be strictly increasing on this component. This is
impossible since at its right endpoint the excess is nonpositive,
by continuity if the endpoint is interior and by
\(W_{\mathbb{B}^3}(R_{\mathbb{B}^3})=0\) otherwise.
\end{proof}

\section{One-variable estimates}\label{app:scalar}

Here \(k\) is a scalar in \(0<k\le1/\sqrt2\) and \(M-M^{-1}=k\)
with \(M>0\). The two estimates below depend only on these parameters
and the definitions of \(P\) and \(A_k\). In their application to
\eqref{eq:main}, the correction to \(P'\) in \eqref{eq:path} reduces
\(P(\pi)\) by \(3\pi k/32\). The supporting planes of \(K\) in
\eqref{eq:integrated} give the term \(kJ(b)\), equal to
\(k(1-\log 2)\) at \(b=1\). For \(t\) sufficiently
close to \(1\), combining \(kJ(b)\) with \((b-1)P(tA_k)\)
limits the loss from \(kJ(1)\) to \(k^2/12\) uniformly in \(b>1\).
Thus the linear term \(k(1-\log 2-3\pi/32)\) survives, together
with the strictly positive remainder \((\pi/32-1/12)k^2\) for \(k>0\).

\begin{proof}[Proof of Lemma~\ref{lem:path}]
For \(\xi > 0\), differentiate the left-hand side of \eqref{eq:scalar}
under the integral sign. Using \(M - M^{-1} = k\) and
\(\sqrt{1 - (2 - M^2)M^2} = M^2 - 1\), we obtain
\[
 \begin{aligned}
 &3\xi^2 \int_0^M
 \frac{s\bigl(\sqrt{1 - (2 - M^2)s^2} - ks\bigr)}
      {(1 + \xi^2 s^2)^{5/2}}\, ds\\
 &\quad = -\xi^2\left[
 \frac{\bigl(1 - (2 - M^2)s^2\bigr)^{3/2}/(2 - M^2 + \xi^2)
       + ks^3}{(1 + \xi^2 s^2)^{3/2}}\right]_{s=0}^{s=M}\\
 &\quad = \frac{\xi^2}{M^{-2} + \xi^2 + k\sqrt{M^{-2} + \xi^2}}.
 \end{aligned}
\]
For the last equality, \(2-M^2=M^{-2}-k^2\) and
\(1+\xi^2 M^2=M^2(M^{-2}+\xi^2)\), so evaluation at the two endpoints
gives
\[
 \frac{\xi^2}{2-M^2+\xi^2}
 \left(1-\frac{k}{\sqrt{M^{-2}+\xi^2}}\right)
 =\frac{\xi^2}{\sqrt{M^{-2}+\xi^2}\,(\sqrt{M^{-2}+\xi^2}+k)}.
\]
The cancelled factor \(\sqrt{M^{-2}+\xi^2}-k\) is positive for
\(\xi>0\), including when \(M=\sqrt2\).
The reciprocal of this derivative may be rewritten as
\begin{equation}\label{eq:tangent}
 1 + \frac{1}{\xi^2}
 + \frac{k}{M^{-1} + \sqrt{M^{-2} + \xi^2}}.
\end{equation}

On the interval \((0,\pi)\), the ratio
\[
 \frac{P'(\theta)}{P''(\theta)}
 = \tan(\theta/2)\,\frac{1 - \tfrac{k}{4}\sin^2(\theta/2)}
                        {1 - \tfrac{k}{2}\sin^2(\theta/2)}
\]
has positive derivative and increases from zero to infinity.
Indeed, the rational factor is positive and nondecreasing in
\(\sin^2(\theta/2)\). Since \(P''>0\) on this interval, the
derivative of \(\xi P'(\theta)-P(\theta)\) with respect to \(\theta\)
changes sign from positive to negative at the unique solution of
\(P'(\theta)/P''(\theta)=\xi\) for \(\xi>0\).
The maximizing angle depends smoothly on \(\xi\), so the maximum
has derivative \(P'(\theta)\) by stationarity. Both the maximum and
the integral are continuous at \(\xi=0\) and vanish there. Thus it
suffices to bound \eqref{eq:tangent} above by \(1/P'(\theta)\) at
the maximizing angle for \(\xi>0\).

Squaring the relation \(\xi = P'(\theta)/P''(\theta)\) and using
\((1 - \tfrac{k}{4}\sin^2(\theta/2))^2 \ge 1 - \tfrac{k}{2}\sin^2(\theta/2)\),
we obtain
\[
 \xi^{-2} \le \cot^2(\theta/2)\left(1 - \frac{k}{2}\sin^2(\theta/2)\right)
 \qquad \text{and} \qquad
 \frac{1}{P'(\theta)} \ge \csc^2(\theta/2) + \frac{k}{4}.
\]
Subtracting gives
\[
 \frac{1}{P'(\theta)} - 1 - \xi^{-2}
 \ge \frac{k}{4}(2 + \cos\theta).
\]
In view of \eqref{eq:tangent}, it therefore suffices to prove that
\[
 \sqrt{M^{-2} + \xi^2} \ge \frac{4}{2 + \cos\theta} - \frac{1}{M} > 0.
\]
From the upper bound on \(\xi^{-2}\) we have
\[
 \xi^2 \ge \frac{\tan^2(\theta/2)}{1 - \tfrac{k}{2}\sin^2(\theta/2)}
 \ge \tan^2(\theta/2)\left(1 + \frac{k}{2}\sin^2(\theta/2)\right).
\]
Applying \((2 + \cos\theta)^2 \ge 4(1 + \cos\theta)\) and substituting
\(k = M - M^{-1}\), we conclude that
\[
 \begin{aligned}[b]
 &\frac{(2 + \cos\theta)^2}{8}
 \left[M^{-2} + \xi^2 - \left(\frac{4}{2 + \cos\theta} - \frac{1}{M}\right)^2\right]\\
 &\quad = \frac{2 + \cos\theta}{M} + \frac{\xi^2(2 + \cos\theta)^2}{8} - 2\\
 &\quad \ge \frac{2 + \cos\theta}{M} + \frac{1 - \cos\theta}{2}
            + \frac{k(1 - \cos\theta)^2}{8} - 2\\
 &\quad = \frac{(3 + \cos\theta - 2M)^2
          + (2 - M^2)(1 + \cos\theta)(3 - \cos\theta)}{8M} \ge 0.
 \end{aligned}\qedhere
\]
\end{proof}

\begin{lemma}[Endpoint estimate]\label{lem:endpoint}
Let \(0 < k \le 1/\sqrt{2}\) and \(A_k = \pi(1 - k/4)\), and let \(P\)
be given by \eqref{eq:path}. Then
\begin{equation}\label{eq:pathlength}
 P(A_k) \ge \frac{A_k^2}{2\pi} - \frac{3\pi k}{32} + \frac{\pi k^2}{32}.
\end{equation}
Moreover, for all \(t < 1\) sufficiently close to \(1\) and every
\(b > 1\),
\[
 (b - 1)P(tA_k) + k \int_0^1 \frac{r(1 - r)}{b^2 - r^2}\, dr
 \ge k(1 - \log 2) - \frac{k^2}{12}.
\]
Finally, \(1 - \log 2 > 3\pi/32\).
\end{lemma}

\begin{proof}
For \(0 \le t \le \pi\), the definition \eqref{eq:path} gives
\[
 P(\pi) = \frac{\pi}{2} - \frac{3\pi k}{32}, \qquad
 P'(\pi) = 1 - \frac{k}{4}, \qquad
 P''(t) = \frac{\sin t}{2}\left(1 - \frac{k}{2}\sin^2(t/2)\right) \ge 0.
\]
By convexity of \(P\), the tangent line at \(\pi\) yields
\[
 P(A_k) \ge P(\pi) - \frac{\pi k}{4} P'(\pi)
 = \frac{A_k^2}{2\pi} - \frac{3\pi k}{32} + \frac{\pi k^2}{32},
\]
which is \eqref{eq:pathlength}. In particular, since \(A_k \ge 3\pi/4\)
and \(k \le 1\), we have \(P(A_k) \ge 9\pi/32 - 3\pi/32 = 3\pi/16 > 1/2\);
by continuity, \(P(tA_k) \ge 1/2\) for all \(t < 1\) sufficiently close
to \(1\), independently of \(b\).

Write
\[
 J(b) = \int_0^1 \frac{r(1 - r)}{b^2 - r^2}\, dr.
\]
At \(b = 1\), canceling the factor \(1 - r\) gives
\[
 J(1) = \int_0^1 \frac{r}{1+r}\, dr = 1 - \log 2.
\] For any \(b > 1\),
we have \((b + 1)/(b + r) \le 2/(1 + r)\) on \([0,1]\); subtracting the
integrands and applying the Cauchy--Schwarz inequality gives
\[
 \begin{aligned}
 J(1) - J(b)
 &= \int_0^1 \frac{r}{1 + r}\,\frac{b + 1}{b + r}\,\frac{b - 1}{b - r}\, dr\\
 &\le \int_0^1 \frac{2r}{(1 + r)^2}\,\frac{b - 1}{b - r}\, dr
 \le \sqrt{\frac{b - 1}{6b}},
 \end{aligned}
\]
where the squared \(L^2\) norms evaluate (using \(\tau = r/(1 + r)\) in the
first integral) to
\[
 \int_0^1 \frac{4r^2}{(1 + r)^4}\, dr = 4 \int_0^{1/2} \tau^2\, d\tau = \frac{1}{6}
 \qquad \text{and} \qquad
 \int_0^1 \frac{(b - 1)^2}{(b - r)^2}\, dr = \frac{b - 1}{b}.
\]
Setting \(x = \sqrt{b - 1}\) and completing the square, we obtain
\[
 \begin{aligned}
 (b - 1)P(tA_k) + k J(b) - k J(1)
 &\ge \frac{x^2}{2} - \frac{kx}{\sqrt{6}}\\
 &= \frac{1}{2}\left(x - \frac{k}{\sqrt{6}}\right)^2 - \frac{k^2}{12}
 \ge -\frac{k^2}{12}.
 \end{aligned}
\]
Finally, the substitution \(s = \tan(\theta/2)\) transforms the integral
below into \(\int_0^1 (1 + s^2)/\bigl(2(1 + s)^2\bigr)\, ds = 1 - \log 2\).
Since \(\int_0^{\pi/2}(1 + \sin\theta + \cos\theta)^2\, d\theta = \pi + 5\),
the Cauchy--Schwarz inequality and \(\pi > 3\) yield
\[
 1 - \log 2
 = \int_0^{\pi/2} \frac{d\theta}{(1 + \sin\theta + \cos\theta)^2}
 \ge \frac{(\pi/2)^2}{\pi + 5} > \frac{3\pi}{32}.
\]
This completes the proof.
\end{proof}

\bigskip
\section*{Acknowledgments}

The authors  acknowledge the use of AI to assist with English-language
editing, manuscript polishing, and preliminary exploration of mathematical
proofs. The authors take full responsibility for all mathematical content,
arguments, and the final version of the manuscript.

\vspace{1cm}
\end{document}